\documentclass[11pt,a4paper]{article}
\usepackage[margin=1.15in]{geometry}
\usepackage[T1]{fontenc}
\usepackage{lmodern,amsmath,amssymb,amsthm,mathtools,mathrsfs}
\usepackage[colorlinks=true,linkcolor=blue!45!black,citecolor=blue!45!black,urlcolor=blue!45!black]{hyperref}
\usepackage{xcolor}

\usepackage{tikz}
\usetikzlibrary{arrows.meta,calc,positioning}
\definecolor{bbmsource}{HTML}{24577D}
\definecolor{bbmterminal}{HTML}{A65A27}
\definecolor{bbmshared}{HTML}{26746C}
\definecolor{bbmextra}{HTML}{9B3D43}
\tikzset{bbmaxis/.style={-{Stealth[length=2mm]},draw=black!75,line width=.55pt},
 bbmone/.style={draw=bbmsource,line width=.9pt,line join=round,line cap=round},
 bbmtwo/.style={draw=bbmterminal,line width=.9pt,line join=round,line cap=round},
 bbmcommon/.style={draw=bbmshared,line width=.75pt,line join=round,line cap=round},
 bbmdisc/.style={draw=bbmextra,line width=.9pt,line join=round,line cap=round,densely dashed},
 bbmflow/.style={-{Stealth[length=2.2mm]},line width=.85pt}}
\hypersetup{pdftitle={Extremes of Reducible Two-Type Branching Brownian Motion with Local Competition},pdfauthor={Mohamed Ali Belloum},pdfsubject={Branching Brownian motion and local competition}}
\usepackage{microtype}
\newtheorem{theorem}{Theorem}[section]
\newtheorem{lemma}[theorem]{Lemma}
\newtheorem{proposition}[theorem]{Proposition}
\newtheorem{technicallemma}{Technical lemma}[section]

\theoremstyle{remark}\newtheorem{remark}[theorem]{Remark}
\newcommand{\E}{\mathbb E}\newcommand{\PP}{\mathbb P}\newcommand{\R}{\mathbb R}\newcommand{\N}{\mathcal N}\newcommand{\X}{\mathscr X}\newcommand{\calE}{\mathcal E}\newcommand{\ind}{\mathbf1}\newcommand{\trans}{\mathsf T}\newcommand{\sem}{\mathsf P}\newcommand{\law}{\mathcal L}
\DeclareMathOperator{\Pois}{Poisson}
\title{Extremes of Reducible Two-Type Branching Brownian Motion with Local Competition}
\author{Mohamed Ali Belloum\\[3pt]\small Independent Researcher, Paris, France\\\small\href{mailto:mohamedali.belloum@gmail.com}{\texttt{mohamedali.belloum@gmail.com}}}
\date{}
\begin{document}
\maketitle
\begin{abstract}
We consider a critical reducible two-type branching Brownian motion in which the first population is a standard branching Brownian motion and emits immigrants of the second type at rate $\alpha>0$. Particles of the second type move independently as Brownian motions and reproduce at a bounded nonincreasing function of their local neighbor count. We show that any nontrivial fixed suppression of reproduction restores the classical Bramson logarithmic correction, in contrast to the critical cascade without competition. Under an additional discrete regularity assumption on the rate, we identify the extremal limit through a stationary interacting system. Moreover, the immigration times and locations of all particles in an extremal window are localized on bounded scales in probability. We construct an infinite interacting system in the critical moving frame and give a coupling argument for existence, uniqueness and attraction of an invariant law with prescribed source marginal. We prove stable convergence relative to the original graphical filtration, including the immigration age and position marks, with the random translation given by the logarithm of the source derivative martingale. The key device is a population of persistent immigrants shared by two coupled systems, providing a dense region in which disagreements contract. A noninteracting subpopulation at the limiting high-density birth rate, together with a terminal exponential change of measure, shows that the normalized terminal extremal process is not an exponentially decorated Poisson process with independent decorations. We also obtain two-sided exponential bounds for the intrinsic maximum, mixed tail bounds and a fixed-window single-cluster expansion.
\end{abstract}
\section{Introduction and main results}
For standard branching Brownian motion (BBM) with binary branching at rate one and unit variance, the rightmost particle is located at distance of order one from the Bramson centering \cite{Bramson}
\begin{equation}\label{eq:center}m_t=\sqrt2t-\frac{3}{2\sqrt2}\log(t\vee1).\end{equation}
Its limiting extremal point process is a randomly shifted decorated Poisson point process \cite{ABK,ABBS}. Reducible branching structures can modify the asymptotic location of the front \cite{BM}. In particular, in the critical two-type cascade with equal diffusion coefficients and reproduction rates, the terminal population is centered at $\sqrt2t-(2\sqrt2)^{-1}\log t$ \cite[Theorem 1.1]{Belloum}. We investigate the effect of suppressing reproduction through local interactions within the terminal population. Unlike independent cascades, descendants of distinct immigrants interact. Consequently, the branching property cannot be applied to the terminal population.

\paragraph{Related work.}
The classical maximum limit and its derivative-martingale shift go back to Bramson \cite{Bramson} and Lalley and Sellke \cite{LS}. The extremal point process was identified in \cite{ABK,ABBS}; Bovier and Hartung \cite{BHmarked} subsequently obtained an extension incorporating genealogical information. Our marks record a different aspect of the genealogy, namely the age and founding position of a terminal immigrant family. The level-set geometry and fluctuations of the classical extremal process and its decorations are studied in \cite{CHL,HLW}; here the object of interest is instead a terminal extremal law whose clusters can interact.

For reducible multitype branching systems, Biggins \cite{Biggins} studied spreading speeds in branching random walks. Belloum and Mallein \cite{BM} identified regimes of anomalous spreading for reducible BBM, and the critical cascade was studied in \cite{Belloum}. The logarithmic transitions have been developed further by Ma and Ren \cite{MRjump,MRintermediate}, including time-dependent approaches to the boundaries between spreading regimes. In these branching models the reproduction and diffusion parameters are deterministic. In contrast, the suppression of reproduction here depends on the evolving terminal population, so the descendants of distinct immigrants no longer evolve independently.

Spatial competition in branching models has been studied through decay of mass \cite{APmass,ABPmass} and density-dependent deaths in branching random walk \cite{MPcomp}. The self-repulsive BBM of Bovier and Hartung \cite{BHrep} provides another comparison: its branching dynamics are modified through a repulsive weighting of trajectories, whereas our local rate is specified directly as a function of the current number of neighbors. Density-dependent fecundity is itself an established mechanism in spatial birth-and-death models \cite{BDPKK}. Our observable is the rightmost individual particle of an immortal terminal population driven by a critical branching source, rather than a mass threshold or a population with competitive deaths. In particular, persistent immigrant roots supply a common population that can protect a moving half-line from the spread of discrepancies.

The equilibrium theory for branching populations with exponential intensity goes back to Kabluchko \cite{Kabluchko}. The fixed-point theory of drifted BBM \cite{CGS,CGS2,CCSZ} supplies the stationary source; in particular, \cite{CGS2} develops a Feller state space for the classical drifted system. Infinite spatial systems and coupling-based uniqueness also have precedents in the stochastic-equation construction of Garcia and Kurtz \cite{GK} and the spatial birth-and-death approach to Gibbs point processes of Baguley, G\"obel and Pappik \cite{BGP}. Our argument addresses a coupled stationary law with a prescribed source marginal and does not rely on global subcriticality of disagreement propagation or on mortality.

Finally, the exponential superposition stability of classical decorated Poisson processes is part of the general point-process theory developed in \cite{MaillardStable}. Related characterizations through Laplace functionals and branching convolution are given in \cite{SZ,MMconv}, under their respective hypotheses. These results explain why the failure of superposition is a useful test of the structure of our normalized terminal law. We prove that the local interaction destroys this particular decorated Poisson structure, even though the derivative-martingale translation survives. The failure concerns the normalized terminal marginal itself, not just the joint law of both types; it does not exclude arbitrary Cox or infinitely divisible representations.

\subsection{Model and notation}
Fix $\alpha,R>0$ and a rate function $f:\mathbb N_0\to[0,1]$. Start with one particle of type 1 at the origin and no particles of type 2. Each particle moves as a standard Brownian motion. A type 1 particle produces one additional particle of type 1 at rate one and one additional particle of type 2 at rate $\alpha$. Type 2 particles produce one additional type 2 particle at rate
\begin{equation}\label{eq:rate}
\beta_v(t)=f(n_t(v)),\qquad
n_t(v)=\sum_{w\in\N_t^{(2)}\setminus\{v\}}\ind_{\{|X_w(t)-X_v(t)|\leq R\}}.
\end{equation}

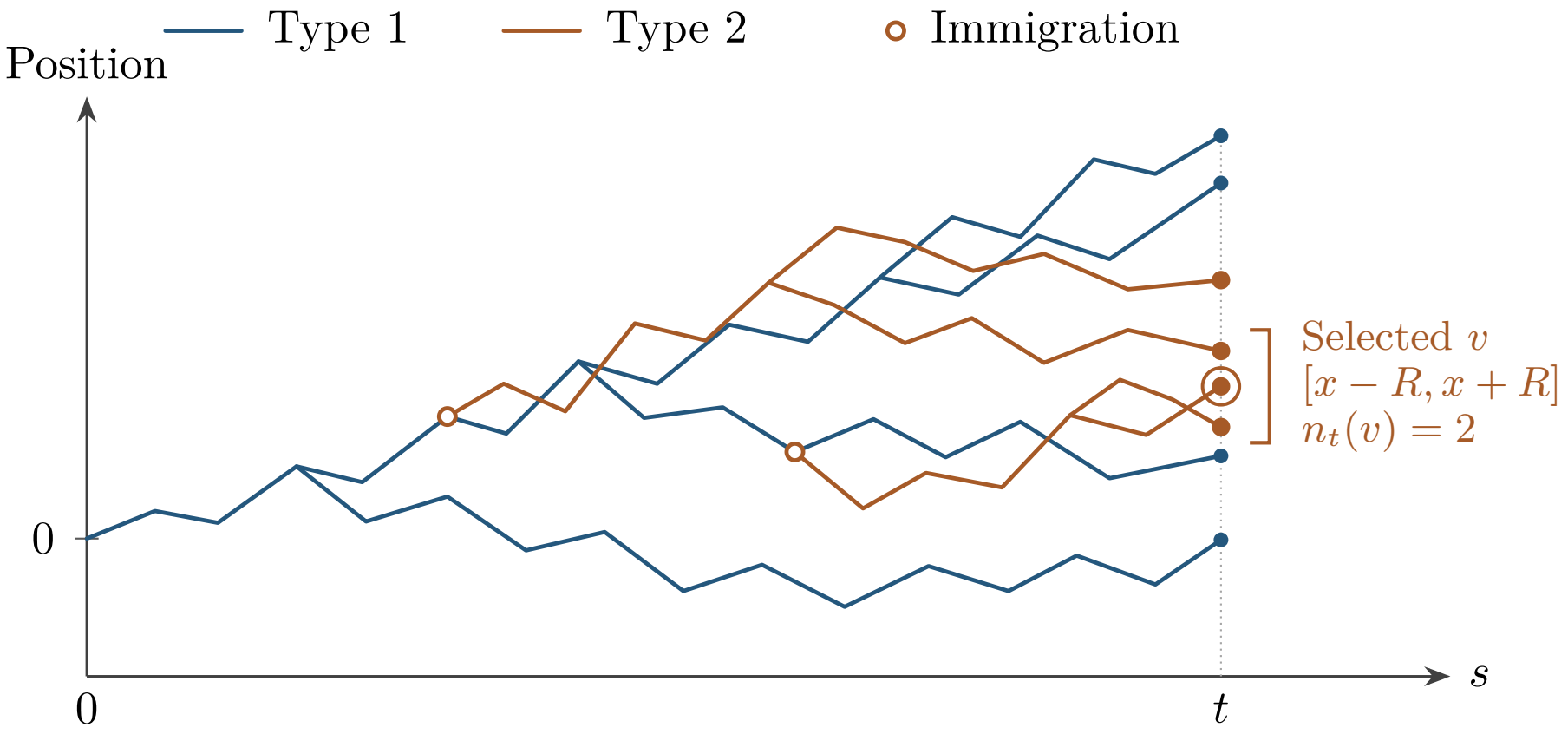
\begin{figure}[tbp]
\centering
\begin{tikzpicture}[x=1cm,y=1cm,font=\small]
  \draw[bbmaxis] (0,0) -- (10.4,0) node[right] {$s$};
  \draw[bbmaxis] (0,0) -- (0,4.42) node[above] {Position};
  \draw[black!35,densely dotted] (8.65,0) -- (8.65,4.05);
  \node[below] at (0,0) {$0$};
  \node[below] at (8.65,0) {$t$};
  \draw[black!65] (-.09,1.05)--(.09,1.05); \node[left] at (-.11,1.05) {$0$};
  \draw[bbmone] (0,1.05)--(.52,1.26)--(1.0,1.17)--(1.6,1.6)--(2.1,1.48)--(2.75,1.98)--(3.2,1.85)--(3.75,2.4)--(4.35,2.23)--(4.9,2.68)--(5.5,2.55)--(6.05,3.04)--(6.65,2.91)--(7.25,3.36)--(7.8,3.18)--(8.65,3.76);
  \draw[bbmone] (1.6,1.6)--(2.13,1.18)--(2.75,1.37)--(3.35,.96)--(3.95,1.1)--(4.55,.65)--(5.15,.85)--(5.78,.53)--(6.42,.84)--(7.03,.65)--(7.55,.92)--(8.15,.7)--(8.65,1.04);
  \draw[bbmone] (3.75,2.4)--(4.25,1.97)--(4.85,2.05)--(5.4,1.71)--(6,1.96)--(6.55,1.67)--(7.12,1.94)--(7.8,1.51)--(8.65,1.68);
  \draw[bbmone] (6.05,3.04)--(6.6,3.5)--(7.12,3.35)--(7.68,3.94)--(8.15,3.83)--(8.65,4.12);
  \draw[bbmtwo] (2.75,1.98)--(3.18,2.23)--(3.65,2.02)--(4.18,2.69)--(4.72,2.56)--(5.2,3.0)--(5.7,2.83)--(6.24,2.54)--(6.75,2.73)--(7.3,2.39)--(7.94,2.64)--(8.65,2.48);
  \draw[bbmtwo] (5.2,3.0)--(5.72,3.42)--(6.24,3.31)--(6.76,3.09)--(7.3,3.22)--(7.94,2.95)--(8.65,3.02);
  \draw[bbmtwo] (5.4,1.71)--(5.92,1.28)--(6.4,1.55)--(6.98,1.44)--(7.5,1.99)--(8.08,1.84)--(8.65,2.21);
  \draw[bbmtwo] (7.5,1.99)--(7.88,2.26)--(8.28,2.11)--(8.65,1.9);
  \foreach \x/\y in {2.75/1.98,5.4/1.71}{
    \draw[draw=bbmterminal,fill=white,line width=.9pt] (\x,\y) circle (1.8pt);
  }
  \foreach \y in {3.76,1.04,1.68,4.12}{\fill[bbmsource] (8.65,\y) circle (1.6pt);}
  \foreach \y in {2.48,3.02,2.21,1.9}{\fill[bbmterminal] (8.65,\y) circle (2pt);}
  \draw[bbmterminal,line width=.8pt] (8.87,1.78)--(9.02,1.78)--(9.02,2.64)--(8.87,2.64);
  \draw[bbmterminal,line width=.75pt] (8.65,2.21) circle (4pt);
  \node[anchor=west,font=\footnotesize,align=left,text=bbmterminal] at (9.13,2.21) {Selected $v$\\[-1pt]$[x-R,x+R]$\\[-1pt]$n_t(v)=2$};
  \draw[bbmone] (.6,4.92)--(1.18,4.92); \node[anchor=west] at (1.24,4.92) {Type 1};
  \draw[bbmtwo] (3.18,4.92)--(3.76,4.92); \node[anchor=west] at (3.82,4.92) {Type 2};
  \draw[bbmterminal,fill=white,line width=.9pt] (6.17,4.92) circle (1.8pt);
  \node[anchor=west] at (6.30,4.92) {Immigration};
\end{tikzpicture}
\caption{Schematic space--time genealogy of the two-type system. Immigration occurs at rate $\alpha$ along the persistent type~1 lines. At the observation time $t$, the selected type~2 particle $v$, at $x=X_v(t)$, has two other type~2 particles within its interaction interval (from different immigrant families in this example), so its birth rate is $f(2)$. Type~1 particles do not enter the neighbor count. All paths are illustrative, not simulated. AI-assisted LaTeX/TikZ schematic.}
\label{fig:model}
\end{figure}

Figure~\ref{fig:model} illustrates the model and the local neighbor count.

We distinguish two sets of assumptions on the rate function. The weaker one is
\begin{equation}\label{eq:A}
\tag{A} f(0)=1,\quad f\text{ nonincreasing},\quad f(k_*)<1\text{ for some integer }k_*\geq1.
\end{equation}
For the stationary identification we impose, in addition to \eqref{eq:A},
\begin{equation}\label{eq:Bass}
\tag{B} \lim_{n\to\infty}(n+1)\big(f(n)-f(n+1)\big)=0.
\end{equation}
Define $\Delta f(n)=f(n)-f(n+1)$ and, under \eqref{eq:Bass},
\begin{equation}\label{eq:cf}
c_f(m)=\sup_{n\geq m}(n+1)\Delta f(n),\qquad m\in\mathbb N_0.
\end{equation}
Then $c_f(0)<\infty$ and $c_f(m)\downarrow0$. Under \eqref{eq:A}, the limit $f_\infty=\lim_{n\to\infty} f(n)$ exists and satisfies $0\leq f_\infty<1$. We do not require $f_\infty=0$. Examples satisfying both assumptions are $f(n)=(1+\kappa n)^{-a}$ for $\kappa,a>0$, $f(n)=e^{-\kappa n}$ for $\kappa>0$, and $f(n)=\ind_{\{n<k_*\}}$ for any integer $k_*\geq1$. For the power law, the mean value theorem gives $(n+1)\Delta f(n)\leq a\kappa(n+1)(1+\kappa n)^{-a-1}\to0$; for the exponential and cutoff the limit is immediate. Both assumptions also permit positive limiting rates, for example $f(n)=\ell+(1-\ell)e^{-\kappa n}$ with $0<\ell<1$. The discrete slope of this function is $(1-\ell)(1-e^{-\kappa})e^{-\kappa n}$. Thus the condition is not restricted to reproduction rates vanishing at high density.

Here and below the parent persists after each birth; a newborn receives an independent Brownian motion and independent proposal clocks. All clocks have independent underlying randomness. In particular there is no death. The construction by thinning rate-one type 2 proposals is dominated by the noninteracting cascade, which is nonexplosive from finite initial conditions. A type 2 particle $v$ has a unique founding immigrant with birth time $s_v$ and position $z_v$. Define
\[
\calE_t^{(i)}=\sum_{v\in\N_t^{(i)}}\delta_{X_v(t)-m_t},\qquad
M_t^{(i)}=\sup_{v\in\N_t^{(i)}}X_v(t),
\]
with the convention $\sup\varnothing=-\infty$. Let $Z_\infty$ be the positive limit of the source derivative martingale in the normalization
$Z_t=\sum_{v\in\N_t^{(1)}}(\sqrt2t-X_v(t))e^{\sqrt2X_v(t)-2t}$.
Write $\rho$ for the limiting law of $\calE_t^{(1)}$ and $\rho_1$ for the decorated Poisson law with center intensity $c_*e^{-\sqrt2x}dx$, where $c_*$ is the source extremal intensity constant in this normalization. Thus $\rho$ is the law of $\trans_{\log Z_\infty/\sqrt2}\mathcal S^\circ$, with $\mathcal S^\circ\sim\rho_1$ independent of $Z_\infty$; $\trans_a$ translates all positions by $a$. The source law $\rho_1$ and all its translates are invariant under BBM with drift $-\sqrt2$ \cite[Theorem 1.1]{CGS}.

In the sequel $n_\mu(v)$ denotes the neighbor count of a terminal particle in a configuration $\mu$, with multiplicities and excluding the particle itself. We reserve $\rho$ and its indexed variants for source probability laws. The sample $\mathcal S^\circ$ refers to the normalized source configuration, whereas $D_i(t)$ below denotes a discrepancy weight.

For $\vartheta>0$ put $S_\vartheta(\mu)=\int e^{\vartheta x}\mu(dx)$ and let $\X_\vartheta$ be the locally finite integer-valued measures with $S_\vartheta<\infty$. Equip it with the topology of weak convergence of the finite measures $e^{\vartheta x}\mu(dx)$ (equivalently, vague convergence plus convergence of $S_\vartheta$).

\begin{theorem}[Centering and localization]\label{th:local}
Under \eqref{eq:A},
\[
M_t^{(2)}=m_t+O_{\PP}(1).
\]
For every $A>0$, writing $r_v=t-s_v$ and $\xi_v=z_v-m_{s_v}$, one has
\begin{equation}\label{eq:local}
\lim_{L,D\to\infty}\limsup_{t\to\infty}\PP\big(\exists v\in\N_t^{(2)}:
 X_v(t)\geq m_t-A,\ (r_v>L\ \text{or}\ |\xi_v|>D)\big)=0,
\end{equation}
The marked measures
\[\sum_{v\in\N_t^{(2)}}\delta_{(X_v(t)-m_t,r_v,\xi_v)}\]
are tight for the vague topology on $\R\times[0,\infty)\times\R$.
For $f\equiv1$ the coefficient is $1/(2\sqrt2)$ by \cite{Belloum}. Thus for $f_\kappa(n)=(1+\kappa n)^{-1}$ the logarithmic coefficient changes discontinuously at $\kappa=0$, from $1/(2\sqrt2)$ to $3/(2\sqrt2)$ for every fixed $\kappa>0$. More generally the same change holds along any family satisfying \eqref{eq:A} at each positive parameter and equal to one at zero; no uniformity in that parameter is asserted.
\end{theorem}

\begin{theorem}[Invariant regime and stable extremal limit]\label{th:main}
Under \eqref{eq:A} and \eqref{eq:Bass} there exists $\bar\vartheta>\sqrt2$ such that the following assertions hold for every $\vartheta\in I=(\sqrt2,\bar\vartheta)$, with $I$ as in the exponent convention of Section \ref{sec:family}. The infinite two-type system with common drift $-\sqrt2$ and rates \eqref{eq:rate} defines a Feller Markov semigroup on $\X_\vartheta^2$. For source marginal $\rho$ (or $\rho_1$ or any fixed translate of $\rho_1$) it has a unique invariant probability law, denoted by $\Pi_\rho$ (respectively $\Pi_1$ or its translate). For the original finite-initial system,
\begin{equation}\label{eq:joint}
(\calE_t^{(1)},\calE_t^{(2)})\ \Longrightarrow\ \Pi_\rho
\quad\text{in }\X_\vartheta^2.
\end{equation}
If $(\mathcal S^\circ,\mathcal Q_{\alpha,f,R})\sim\Pi_1$ is independent of $Z_\infty$, then
\begin{equation}\label{eq:shift}
\Pi_\rho=\law\left(\trans_{\log Z_\infty/\sqrt2}
(\mathcal S^\circ,\mathcal Q_{\alpha,f,R})\right).
\end{equation}
Here translation acts on both coordinates. More precisely, let $\mathcal M_t$ denote the marked measure of Theorem \ref{th:local}, and let $\mathscr F_\infty$ be the sigma field generated by the natural graphical history. There is a jointly distributed triple $(\mathcal S^\circ,\mathcal Q_{\alpha,f,R},\mathcal M^\circ)$, with first two coordinates of law $\Pi_1$, independent of $\mathscr F_\infty$ on an extension, such that $\operatorname{pr}_x\mathcal M^\circ=\mathcal Q_{\alpha,f,R}$ almost surely and
\begin{equation}\label{eq:stable-main}
 (\calE_t^{(1)},\calE_t^{(2)},\mathcal M_t)
 \xrightarrow{\mathrm{stably}}
 \big(\trans_{\delta_Z}\mathcal S^\circ,\trans_{\delta_Z}\mathcal Q_{\alpha,f,R},\mathfrak T_{\delta_Z}\mathcal M^\circ\big),
 \qquad \delta_Z=\frac{\log Z_\infty}{\sqrt2}.
\end{equation}
Here $\mathfrak T_a$ translates the first and third mark coordinates by $a$ and leaves the age coordinate unchanged; the marked topology is vague, and the unmarked topology is that of $\X_\vartheta^2$. Stability means convergence against bounded $\mathscr F_\infty$-measurable multipliers and bounded continuous tests of the triple. The law of $\mathcal M^\circ$ jointly with the endpoint is obtained from the normalized stationary dynamics by observing immigrations over increasing finite past windows. In particular, writing $F_{\max}(x)=\PP(\max\mathcal Q_{\alpha,f,R}\leq x)$, the centered type 2 maximum converges to the law with distribution function $\E[F_{\max}(x-\log Z_\infty/\sqrt2)]$ at its continuity points.
\end{theorem}

\begin{theorem}[Failure of the decorated Poisson structure]\label{th:nonpoisson}
Assume \eqref{eq:A} and \eqref{eq:Bass}. For every sufficiently large integer $n$,
\begin{equation}\label{eq:nonp-main}
 \trans_{\log n/\sqrt2}\mathcal Q_{\alpha,f,R}
 \not\overset{d}=\sum_{j=1}^n\mathcal Q_{\alpha,f,R}^{(j)},
\end{equation}
where the summands are independent copies of the normalized terminal process. In particular $\mathcal Q_{\alpha,f,R}$ is not a decorated Poisson process with center intensity $ce^{-\sqrt2x}dx$ and i.i.d. decorations independent of the centers, for any deterministic $c>0$.
\end{theorem}

\noindent Theorem \ref{th:local} is proved using moment bounds alone. Sections \ref{sec:construction}--\ref{sec:limit} develop the proof of Theorem \ref{th:main}; the graphical coupling and the conditional likelihood estimate in Section \ref{sec:sync} are the main technical ingredients. Conditioning on the original finite history yields stable convergence, and finite-window marked kernels yield the marked limit. Section \ref{sec:tails} gives quantitative tail bounds and a fixed-window expansion. Section \ref{sec:nonpoisson} proves Theorem \ref{th:nonpoisson}, using a stationary colored system and a terminal tilt of its autonomous reference population.

\section{Uniform reduction of family growth}\label{sec:family}
For a type 2 particle present at time $s$ at position $z$, let $\mathcal F_{s,t}$ denote its same-type descendants, including its persistent line. At each subsequent birth, descendants are assigned uniquely to their ancestor at time $s$.
\begin{lemma}[Uniform family contraction]\label{lem:family}
Suppose $R>0$ and \eqref{eq:A} holds. For any compact $J\subset(0,\infty)$ there exist $C<\infty$ and $\eta>0$ such that, uniformly in the initial environment and $\vartheta\in J$,
\begin{equation}\label{eq:family}
\E\left[\sum_{v\in\mathcal F_{s,t}}e^{\vartheta(X_v(t)-z)}\mid\mathscr F_s\right]
\leq C e^{(1+\vartheta^2/2-\eta)(t-s)}.
\end{equation}
The same bound holds conditional on the entire source and its immigration schedule, provided future type 2 Brownian motions and proposal marks remain independent. With drift $-\sqrt2$ the exponent on the right is decreased by $\sqrt2\vartheta$.
\end{lemma}
\begin{proof}
First use zero drift and an interval of length one. Couple the family to a rate-one BBM started at its root by using the same potential genealogy. The interacting family is a subset of this noninteracting tree. In the latter tree prescribe exactly $k_*+1$ proposals by the persistent root in $k_*+1$ disjoint ordered subintervals of $(0,1)$, and no other births up to time one. Require all $k_*+2$ concatenated paths to stay in $[-R/4,R/4]$ relative to the root, and require the last uniform mark to exceed $f(k_*)$. These clock, Brownian and mark requirements have joint probability $p_0>0$: conditional on the specified proposal times, the independent Brownian increments can all be confined in sufficiently small intervals with a probability bounded away from zero. If any of the first $k_*$ proposals is rejected, the corresponding reference child is absent from the interacting family. Otherwise the root has at least $k_*$ neighbors at the final proposal, so monotonicity gives an acceptance probability at most $f(k_*)$, and this proposal is rejected. In both cases the reference sum exceeds the interacting sum by at least $e^{-R\sup J/4}$ on the event. This argument is unaffected by any additional particles. By the many-to-one identity, the expected reference sum is $e^{1+\vartheta^2/2}$. Put $b=\sup J$ and $\epsilon=p_0\exp(-Rb/4-1-b^2/2)\in(0,1)$. Writing $S_1^{\rm int}$ for the relative family weight, we have, uniformly in $\vartheta\in J$,
\[
\E[S_1^{\rm int}\mid\mathscr F_0]
\leq e^{1+\vartheta^2/2}-p_0 e^{-Rb/4}
\leq (1-\epsilon)e^{1+\vartheta^2/2}.
\]

Apply the one-unit estimate conditionally at successive integer times to every existing descendant and sum. Independence of different interacting families is not used. For the last fractional interval use the reference BBM bound. This proves \eqref{eq:family} with $\eta=-\log(1-\epsilon)$. Deterministic translation gives the drifted version. Revealing the source and immigration schedule does not reveal the type 2 Brownian increments or proposal marks, proving the conditional statement.
\end{proof}
\paragraph{Exponent convention.}
Choose a compact neighborhood $J\subset(0,\infty)$ of $\sqrt2$ in Lemma \ref{lem:family}, with the resulting uniform $\eta>0$. Choose $\bar\vartheta>\sqrt2$ such that $[\sqrt2,\bar\vartheta]\subset J$, $\bar\vartheta<2\sqrt2$, and
\[
 \frac{(\bar\vartheta-\sqrt2)^2}{2}<1-f_\infty,
 \qquad \bar\vartheta(\bar\vartheta-\sqrt2)<\eta.
\]
Such a choice is possible since $f_\infty<1$ and $\eta>0$. Fix $I=(\sqrt2,\bar\vartheta)$. For every $\vartheta\in I$,
\begin{equation}\label{eq:lambda}
 \lambda_\vartheta=\eta-\tfrac12(\vartheta-\sqrt2)^2>\vartheta^2/2-1>0.
\end{equation}
Moreover $d_\vartheta=\vartheta^2/2-\sqrt2\vartheta<0$ and $d_\vartheta+f_\infty<0$. These conditions cover family contraction, contraction in a dense region, Brownian decay of persistent immigrants, and the terminal tilt of Section \ref{sec:nonpoisson}, respectively. In the critical frame the bound for a family of age $r$ is $Ce^{-\lambda_\vartheta r}$ times its initial weight. Whenever auxiliary exponents are needed, choose $\sqrt2<\vartheta_-<\vartheta<\vartheta_+<\bar\vartheta$; throughout the arguments on $I$ take a common fractional moment exponent
\[
 0<p<\min\left(1,\frac{\sqrt2}{\bar\vartheta+1/2}\right).
\]
Lemma \ref{lem:source} below supplies this moment for every exponent in $I$. Constants need not be uniform in the choice of exponents.

\section{Fractional moments and localization}\label{sec:moments}
\begin{lemma}[Source moments]\label{lem:source}
For every $\vartheta>\sqrt2$ and $0<p<\sqrt2/(\vartheta+1/2)$, one has
\begin{equation}\label{eq:source}
\sup_{t\geq0}\E[S_\vartheta(\calE_t^{(1)})^p]<\infty.
\end{equation}
The same moment is finite under $\rho$ and $\rho_1$. Furthermore, for the centered original source, or a stationary source with marginal $\rho$ or $\rho_1$, integrals of $S_\vartheta$ over intervals of length at most one have uniformly bounded $p$th moments.
\end{lemma}
\begin{proof}
Write $\widehat M_t=M_t^{(1)}-m_t$ and $\delta=\vartheta-\sqrt2>0$. For $t>0$ and $v\leq u$, Cortines, Hartung and Louidor \cite[Lemma 4.2, (4.12)]{CHL} give
\[
\E[\calE_t^{(1)}([v,\infty));\widehat M_t\leq u]
\leq C e^{-\sqrt2v}(u-v+1)(u^++1)(e^{-v^2/(4t)}+e^{v/2}).
\]
We use only $u\geq0$, so $u^+=u$, and bound $e^{-v^2/(4t)}$ by one. The case $t=0$ is immediate from the single initial particle.
Use $e^{\vartheta y}=\vartheta\int_{-\infty}^y e^{\vartheta v}dv$ and Tonelli to bound the truncated exponential sum by
\[
C(u+1)\int_{-\infty}^{u} e^{\delta v}(u-v+1)(1+e^{v/2})dv
\leq C_\vartheta(1+u)e^{(\delta+1/2)u}.
\]
The classical uniform BBM upper-tail bound $\PP(\widehat M_t>u)\leq C(1+u)e^{-\sqrt2u}$ (see \cite[Lemma 2.8]{CHL} for $u\geq1$ and use the bound by one for $0\leq u<1$) and Markov's inequality, with $u=\log x/(\vartheta+1/2)$, yield
\[
\PP(S_\vartheta(\calE_t^{(1)})>x)\leq C(1+\log x)x^{-\sqrt2/(\vartheta+1/2)},\qquad x\geq1.
\]
This proves \eqref{eq:source} for $0<p<\sqrt2/(\vartheta+1/2)$ by tail integration. The moment transfers to $\rho$ by lower semicontinuity of the exponential sum under vague convergence. In the independent-shift representation of $\rho$, restrict the positive shift factor $Z_\infty^{\vartheta p/\sqrt2}$ to an event on which it is bounded below by a positive constant and has positive probability; this proves the same moment under $\rho_1$.

For a block $[a,a+\ell]$, $\ell\leq1$, write $S(s)$ for the source weight in the relevant frame. By many-to-one,
\[
\E[S(a+r)\mid\mathscr F_a]=S(a)\begin{cases}
e^{(1+\vartheta^2/2)r-\vartheta(m_{a+r}-m_a)},&\text{original frame},\\
e^{(\vartheta-\sqrt2)^2r/2},&\text{stationary frame}.
\end{cases}
\]
Both multipliers are uniformly bounded for $0\leq r\leq1$. Conditional Jensen yields
\[
\E\left[\left(\int_a^{a+\ell}S(s)\,ds\right)^p\right]
\leq\E\left[\left(\int_0^\ell\E[S(a+r)\mid\mathscr F_a]dr\right)^p\right]
\leq C\E[S(a)^p],
\]
which is uniformly bounded in $a$.
\end{proof}
\begin{lemma}[Uniform type 2 moment]\label{lem:moment}
For $\vartheta\in I$ and the common $p$ fixed in the exponent convention,
\begin{equation}\label{eq:uniform2}
\sup_{t\geq0}\E[S_\vartheta(\calE_t^{(2)})^p]<\infty.
\end{equation}
In the homogeneous critical frame with stationary source, the same uniform bound holds whenever the initial type 2 $p$th moment of $S_\vartheta$ is finite, with a bound depending only on that moment and the source law.
\end{lemma}
\begin{proof}
Condition on the entire type 1 evolution, then on its immigration calendar. Lemma \ref{lem:family} and Campbell's formula give in the original model
\begin{equation}\label{eq:kernel}
\E[S_\vartheta(\calE_t^{(2)})\mid\text{source}]
\leq C\alpha\int_0^t k_\vartheta(t-s)S_\vartheta(\calE_s^{(1)})ds,
\quad k_\vartheta(r)=(1+r)^{3\vartheta/(2\sqrt2)}e^{-\lambda_\vartheta r}.
\end{equation}
Indeed $(t\vee1)/(s\vee1)\leq1+t-s$. Put $q=3\vartheta/(2\sqrt2)$ and $J_{t,n}=\int_{(t-n-1)\vee0}^{(t-n)\vee0}S_\vartheta(\calE_s^{(1)})\,ds$. By conditional Jensen and subadditivity,
\begin{align*}
\E[S_\vartheta(\calE_t^{(2)})^p]
&\leq C\E\left[\left(\sum_{n\geq0}(n+2)^q e^{-\lambda_\vartheta n}J_{t,n}\right)^p\right]\\
&\leq C\sum_{n\geq0}(n+2)^{pq}e^{-p\lambda_\vartheta n}\E[J_{t,n}^p]\\
&\leq C'\sum_{n\geq0}(n+2)^{pq}e^{-p\lambda_\vartheta n}<\infty.
\end{align*}
The bound is independent of $t$. In the homogeneous frame replace the kernel by $e^{-\lambda_\vartheta r}$, and add $Ce^{-\lambda_\vartheta t}S_\vartheta(\mu_2)$ for the descendants of initial particles. Conditioning on the initial configuration as well as future source and calendar is legitimate because the future type 2 drivers are independent of them. The original finite-initial estimate uses only \eqref{eq:A}. For the homogeneous infinite system under \eqref{eq:A} and \eqref{eq:Bass}, the estimates extend by the construction of Section \ref{sec:construction}, or by Fatou on finite truncations with the full source fixed.
\end{proof}
\begin{proof}[Proof of Theorem \ref{th:local}]
The upper tail of $M_t^{(2)}-m_t$ is bounded by $Ce^{-p\vartheta A}$ at level $A$, using \eqref{eq:uniform2}. For the lower tail fix $L>0$ and, for $t>L$, choose the rightmost type 1 particle at $t-L$, follow its persistent line, and take its first immigrant before $t$. The probability of no such immigrant is $e^{-\alpha L}$. Otherwise the concatenated source and immigrant displacement over the $L$ time units is $N(0,L)$, conditional on the immigration time and initial configuration. Competition cannot remove this line. Since $m_t-m_{t-L}\leq\sqrt2 L$, the lower tail at $-A$ is at most
\[
e^{-\alpha L}+\PP(\widehat M_{t-L}<-A/2)+\PP(B_L<\sqrt2 L-A/2).
\]
For each fixed $L$, classical tightness of the source maximum and the Gaussian tail yield
\[
 \lim_{A\to\infty}\limsup_{t\to\infty}
 \PP(M_t^{(2)}-m_t<-A)\leq e^{-\alpha L}.
\]
Only now let $L\to\infty$; in particular, the Gaussian term is sent to zero while $L$ is still fixed. This proves the lower bound. The zero-competition assertion follows from \cite[Theorem 1.1]{Belloum}.

For localization, restrict \eqref{eq:kernel} to ages $r>L$. The same fractional moment calculation bounds the probability of at least one such particle above $m_t-A$ by
\[
C_A\sum_{n\geq\lfloor L\rfloor}(n+2)^{3p\vartheta/(2\sqrt2)}e^{-p\lambda_\vartheta n}.
\]
To control founding positions choose $\vartheta_-<\vartheta<\vartheta_+$ in $I$. If $\xi=z-m_s<-D$, then $e^{\vartheta\xi}\leq e^{-(\vartheta-\vartheta_-)D}e^{\vartheta_-\xi}$. If $\xi>D$, use $e^{\vartheta\xi}\leq e^{-(\vartheta_+-\vartheta)D}e^{\vartheta_+\xi}$. The kernel at $\vartheta$ remains unchanged. Lemma \ref{lem:source} and the same block argument give respective probability bounds $C_Ae^{-p(\vartheta-\vartheta_-)D}$ and $C_Ae^{-p(\vartheta_+-\vartheta)D}$ with the common $p$ fixed in the exponent convention. Their sum proves \eqref{eq:local}. Counts on compact sets of the marked space are bounded by $e^{\vartheta A}S_\vartheta(\calE_t^{(2)})$ for some $A$, yielding vague tightness by the standard compact exhaustion criterion for point measures.
\end{proof}
\begin{remark}
Localization concerns actual genealogical ancestors, not all indirect influences through competition. Discarding old families does not in itself justify replacing the interacting dynamics by a system started recently from an empty terminal population.
\end{remark}

\section{The infinite system and its semigroup}\label{sec:construction}
Throughout this and the following sections assume \eqref{eq:A} and \eqref{eq:Bass}. This section concerns the homogeneous moving frame: all particles have drift $-\sqrt2$. Fix $\vartheta\in I$. We first give a stability estimate for finite initial systems. In a common graphical construction, every initial particle has a label, every potential birth has a fresh label determined by the parent and its proposal index, and each label has its own independent Brownian driver and Poisson clocks. A rejected proposal never becomes accepted later for that label. A label common to two systems therefore has identical position and path in both. In the absence of death a discrepancy in a label persists, although it can move arbitrarily far to the left.

\begin{lemma}[Finite-time disagreement bound]\label{lem:disagree}
Suppose that every common initial label has the same type and initial position in both systems, with identical Brownian and marked Poisson drivers, and that all other initial labels are distinct. Write $\Delta_t^{(i)}$ for their symmetric difference of labels of type $i$. Set
\[
D_i(t)=\sum_{w\in\Delta_t^{(i)}}e^{\vartheta Y_w(t)},\qquad D(t)=D_1(t)+D_2(t).
\]
For every $T<\infty$ there is $C_T<\infty$ independent of the initial finite configurations such that
\begin{equation}\label{eq:finiteD}
\E D(T)\leq C_T D(0),\qquad
\PP(\sup_{0\leq t\leq T}D(t)>a)\leq C_T D(0)/a\quad(a>0).
\end{equation}
\end{lemma}
\begin{proof}
For a common type 2 parent, let $n$ denote its common neighbors, excluding itself, and $a,b$ the respective exclusive neighbors. Its discrepant birth intensity under a shared uniform mark is
\begin{equation}\label{eq:diff}
|f(n+a)-f(n+b)|=\sum_{j=\min(a,b)}^{\max(a,b)-1}\Delta f(n+j).
\end{equation}
If this is positive, attribute the newborn discrepancy uniformly to one of the $a+b$ exclusive neighbors, using a fresh independent auxiliary uniform variable. For any particular such neighbor the attributed intensity satisfies
\begin{equation}\label{eq:attrib}
\frac{|f(n+a)-f(n+b)|}{a+b}
\leq \sup_{\ell\geq n}\Delta f(\ell).
\end{equation}
Indeed $|a-b|\leq a+b$, and the telescoping sum has $|a-b|$ terms. A discrepant birth from an exclusive parent is attributed to that parent. Fix an exclusive particle at $y$. Partition $[y-R,y+R]$ into two disjoint intervals of diameter at most $R$. In either interval with $k\geq1$ common particles, each has at least $k-1$ common neighbors. For every $\ell\geq k-1$ one has $k\Delta f(\ell)\leq(\ell+1)\Delta f(\ell)\leq c_f(0)$. Thus the total intensity of common-parent discrepancies attributed to the exclusive particle is at most $2c_f(0)$.
In weighted sums, multiply this bound by $e^{\vartheta R}$. Its own birth intensity is at most one. Set $d=\vartheta^2/2-\sqrt2\vartheta$, $a_0=1+d=(\vartheta-\sqrt2)^2/2$, and $b_0=a_0+2c_f(0) e^{\vartheta R}$. It\^o's formula and the birth compensators imply
\[
\E D_1(t)=e^{a_0t}D_1(0),\qquad
\frac{d}{dt}\E D_2(t)\leq b_0\E D_2(t)+\alpha\E D_1(t).
\]
The derivative inequality may equivalently be read in integrated form. The last term comes from immigrants emitted by exclusive type 1 particles. Variation of constants proves the first assertion. Because labels never disappear and every birth adds a nonnegative weight, $e^{-dt}D(t)$ is a nonnegative submartingale on finite horizons, with integrability supplied by reference BBM domination. Doob's maximal inequality proves the second assertion, with a possibly larger $C_T$.
\end{proof}

\begin{technicallemma}[Reference reservoir on a bounded time interval]\label{lem:reservoir}
For any $\vartheta>0$ and deterministic initial configurations $(\mu_1,\mu_2)\in\X_\vartheta^2$, the noninteracting reference cascade can be constructed on a countable collection of independent drivers. Write $b_w$ for the reference birth time of label $w$ (zero for initial labels), and $Y_w$ for its persistent trajectory. For $T<\infty$, put
\[
\mathcal R_T=\sum_{w:b_w\leq T}\sup_{b_w\leq u\leq T}e^{\vartheta Y_w(u)}.
\]
Then
\begin{equation}\label{eq:reservoir}
\E\mathcal R_T\leq C_T\big(S_\vartheta(\mu_1)+S_\vartheta(\mu_2)\big).
\end{equation}
In particular, on $[0,T]$ only finitely many reference labels visit any fixed right half-line, and their proposed births there form a finite set. Every finite interacting truncation is a thinning of this same reservoir.
\end{technicallemma}
\begin{proof}
Enumerate the initial atoms, with multiplicities, and assign independent reference trees to the roots. Each potential label has an independent Brownian driver and marked Poisson random measures on absolute time, of rate one for same-type proposals and (for type 1 only) rate $\alpha$ for immigrant proposals. Marks for acceptance and attribution are independent uniform variables, independent also of all Brownian drivers. An atom of an appropriate proposal measure after activation generates a unique child label, indexed by its parent, proposal kind and atom index; its own independent drivers are activated at that time. The reference construction accepts all proposals. Each reference tree from a single initial atom is nonexplosive, and the union of countably many such trees defines the reservoir. Initial configurations that are compared in a coupling use a common reservoir, identifying precisely the chosen common initial labels and their potential descendants. A rejected reference child and its descendants are absent from that interacting system.

Let $U_i(t)$ be the reference weight of type $i$, and put $a_0=(\vartheta-\sqrt2)^2/2$. By the many-to-one identity and Tonelli,
\[
\E U_1(t)=e^{a_0t}S_\vartheta(\mu_1),\qquad
\E U_2(t)=e^{a_0t}\big(S_\vartheta(\mu_2)+\alpha tS_\vartheta(\mu_1)\big).
\]
The expected sum of the weights at birth of labels born in $(0,T]$ is therefore
\[
\int_0^T\big((1+\alpha)\E U_1(s)+\E U_2(s)\big)\,ds.
\]
For every label, conditional on its birth position and birth time, the expected supremum of its subsequent exponential weight up to $T$ is bounded by its birth weight times
\[
C_{\vartheta,T}'=\E\exp\left(\vartheta\sup_{0\leq u\leq T}(B_u-\sqrt2u)\right)<\infty.
\]
The same bound applies to each initial label. Summation gives \eqref{eq:reservoir}. If a label visits $[-A,\infty)$ by $T$, it contributes at least $e^{-\vartheta A}$ to $\mathcal R_T$. This proves the claimed local finiteness of the set of visiting labels; each such label has only finitely many proposals in a bounded time interval. The thinning construction for finite truncations is immediate from the common drivers. For random initial configurations of finite weight almost surely, all the almost-sure conclusions hold by conditioning on the initial state, even if its weight has infinite expectation.
\end{proof}

\begin{technicallemma}[Summation of localized stochastic integrals]\label{lem:summation}
Let $(B_j)_{j\geq1}$ be independent Brownian drivers in a given filtration, $h_j$ predictable integrands, and $A_j$ nonnegative increasing weighted jump sums with predictable compensators $C_j(t)=\int_0^t a_j(s)\,ds$. Suppose that for each $T<\infty$, almost surely,
\[
Q_T:=\int_0^T\sum_{j\geq1}|h_j(s)|^2\,ds<\infty,
\qquad C_T:=\sum_{j\geq1}C_j(T)<\infty.
\]
Then the Brownian integrals sum to a continuous local martingale, and the compensated jump sums to a local martingale, with convergence of the respective stopped sums in $L^2$ and $L^1$ in the supremum norm on bounded intervals.
\end{technicallemma}
\begin{proof}
Write $M^{(n)}=\sum_{j\leq n}\int_0^\cdot h_j\,dB_j$ and $J^{(n)}=\sum_{j\leq n}(A_j-C_j)$, taking $A_j(0)=0$. Set $\sigma_k=\inf\{t:Q_t+C_t\geq k\}\wedge k$. The integrals defining $Q$ and $C$ are continuous and adapted. For $n>m$, orthogonality and Doob's inequality give
\begin{align*}
\E\sup_{t\leq T}|M^{(n)}_{t\wedge\sigma_k}-M^{(m)}_{t\wedge\sigma_k}|^2
&\leq4\E\int_0^{T\wedge\sigma_k}\sum_{m<j\leq n}|h_j(s)|^2\,ds\\
&\xrightarrow[m,n\to\infty]{}0.
\end{align*}
For the jumps, compensation and monotonicity yield
\begin{align*}
\E\sup_{t\leq T}|J^{(n)}_{t\wedge\sigma_k}-J^{(m)}_{t\wedge\sigma_k}|
&\leq \E\sum_{m<j\leq n}(A_j+C_j)(T\wedge\sigma_k)\\
&=2\E\sum_{m<j\leq n}C_j(T\wedge\sigma_k)\longrightarrow0.
\end{align*}
Both limits follow by dominated convergence, with total stopped integrals bounded by $k$. The stopped limits are martingales (continuous for the Brownian sum), and $\sigma_k\uparrow\infty$ almost surely. This proves the assertion. The argument applies under any regular conditional law in which the stated driver and compensator assumptions hold.
\end{proof}

\begin{proposition}[Graphical construction and Feller continuity]\label{prop:construct}
Under \eqref{eq:A} and \eqref{eq:Bass}, for any $\vartheta>0$ the two-type system with critical drift is well defined from every initial configuration in $\X_\vartheta^2$, and its transition semigroup maps bounded continuous functions to bounded continuous functions (the $C_b$-Feller property). The graphical coupling and \eqref{eq:finiteD} extend to infinite configurations with finite initial disagreement weight.
\end{proposition}
\begin{proof}
Use the common reference reservoir of Technical Lemma \ref{lem:reservoir}. The filtration used in the construction is generated by the initial state and by the underlying drivers up to the current time, with its usual augmentation; it does not reveal the future reference tree. In particular a potential birth time is a stopping time and the unused increments of the drivers of its child have their original law. 
\emph{Construction.} Put $\mu_i^\ell=\mu_i|_{[-\ell,\infty)}$ and
\[
u_\ell=\sum_{i=1}^2\int_{(-\infty,-\ell)}e^{\vartheta x}\mu_i(dx)\downarrow0.
\]
Choose $\ell_j\uparrow\infty$ with $u_{\ell_j}\leq2^{-3j}$, and write $D_t^{j,k}$ for the disagreement weight between the corresponding thinnings. By \eqref{eq:finiteD},
\[
\sum_{j\geq1}\PP\left(\sup_{t\leq T}D_t^{j,j+1}>2^{-j}\right)
\leq C_T\sum_{j\geq1}2^ju_{\ell_j}<\infty.
\]
Borel--Cantelli and the triangle inequality imply, almost surely for each integer $T$,
\[
\lim_{j\to\infty}\sup_{k\geq j}\sup_{t\leq T}D_t^{j,k}
\leq\lim_{j\to\infty}\sum_{r\geq j}\sup_{t\leq T}D_t^{r,r+1}=0.
\]
For any $A>0$, the number of discrepant labels in $[-A,\infty)$ is bounded by $e^{\vartheta A}D_t^{j,k}$ and is integer-valued. Hence the labelled restrictions stabilize uniformly on $[0,T]$. Taking integer $A,T$ gives a compatible adapted limit. In the notation of Technical Lemma \ref{lem:reservoir}, $\mathcal R_T<\infty$ gives uniform summability of reference label weights. In particular the weighted measures converge uniformly on $[0,T]$ in the bounded-Lipschitz metric, since that distance is bounded by the disagreement weight. The limit is c\`adl\`ag and has finite weight. For each proposal in a bounded region, all relevant neighboring labels lie within distance $R$ of its position. Local stabilization therefore yields the original acceptance decision, using the pre-proposal configuration. The limit is an adapted thinning.

\emph{Uniqueness and stability.} Compare two adapted thinnings, and let $I_w(t)$ be the indicator that label $w$ is exclusive at time $t$. It is zero before the exclusive birth (unless initially exclusive) and one thereafter. Let $A_i$ be the sum of birth-position weights of discrepancies of type $i$, and $a_i$ its predictable density. The pointwise estimates of Lemma \ref{lem:disagree} give
\[
 a_1(t)=D_1(t-),\qquad
 0\leq a_2(t)\leq K_\vartheta D_2(t-)+\alpha D_1(t-),
 \quad K_\vartheta=1+2e^{\vartheta R}c_f(0).
\]
With $d=\vartheta^2/2-\sqrt2\vartheta$, It\^o's formula for finite label sums and Technical Lemma \ref{lem:summation} yield
\[
D_i(t)=D_i(0)+M_i(t)+\int_0^t(d D_i(s-)+a_i(s))\,ds,
\]
where $M_i$ is the sum of the Brownian integrals with integrands $\vartheta I_w(s-)e^{\vartheta Y_w(s)}$ (set to zero before activation) and compensated birth jumps. Indeed, the total quadratic variation integral and total compensator integral are bounded respectively by
\[
\vartheta^2T\mathcal R_T^2,
\qquad (1+K_\vartheta+\alpha)T\mathcal R_T.
\]
The un-compensated weight sums converge uniformly by the reservoir bound. For deterministic initial states, $\E\mathcal R_T<\infty$; dominated convergence in the stopped equations thus removes localization (no second moment of $\mathcal R_T$ is required). In particular, with $K'=\max(1+\alpha,K_\vartheta)$,
\[
\E D(t)\leq D(0)+(d+K')\int_0^t\E D(s)\,ds,
\qquad \E D(t)\leq e^{(d+K')t}D(0).
\]
Here $d+K'\geq0$. Equal initial labelled states give $D(t)=0$ almost surely at every rational $t$, hence indistinguishability by right continuity. The same decomposition makes $e^{-dt}D(t)$ a nonnegative submartingale on finite horizons, yielding \eqref{eq:finiteD} by Doob's inequality. Random initial states can be treated conditionally. These bounds also show that arbitrary left truncations converge in probability to the same limit, by comparison with the constructed thinning and the vanishing initial tail.

\emph{Restart and compatibility.} At a deterministic restart time $s$, condition on the natural past. The increments after $s$ of the countable family of Brownian motions and Poisson random measures are independent of that past. The active labels and their types and positions at $s$ are past-measurable. Future child labels not yet activated can be relabelled by their new roots and subsequent proposal indices; conditional on the past, this relabelling uses independent unused drivers and preserves their product law. In particular, future labels attached to already rejected proposals are not reused. The continuation of each thinning uses the same original rates, and pathwise uniqueness identifies it with the construction started from the current state and these unused drivers. This proves the Markov property (also for the coupled labelled processes at deterministic restarts). Measurable enumerations of initial atoms and limits of finite adapted truncations give a measurable transition kernel. Auxiliary attribution marks are read only at the proposals at which they are used. They affect neither marginal dynamics nor the natural-past independence of unused drivers.

The construction is compatible with the choice of exponential weight: if the initial state lies in both $\X_\vartheta^2$ and $\X_\psi^2$, choose the common truncations with both initial tail weights bounded by $2^{-3j}$. Apply \eqref{eq:finiteD} and Borel--Cantelli separately to the two weights. The two limits agree locally on every bounded time interval and every right half-line, hence have the same labels and trajectories; alternatively use the pathwise uniqueness argument for either weight and the common reservoir. The conclusion for any fixed finite collection of exponents follows in the same way. All moment estimates at different exponents in subsequent sections therefore concern the same evolution.

To prove Feller continuity, suppose $\mu_i^n\to\mu_i$ in $\X_\vartheta$. Their weighted tails on the left are uniformly small as $\ell\to\infty$. Truncate at a level $-\ell$ which is not an atom of either limit. The resulting finite configurations have eventually the same number of particles, with matched positions tending to one another: convergence of weighted measures rules out a particle escaping to $+\infty$. For the truncated processes, use matched Brownian paths and clocks. The reference trees up to a fixed $T$ have finitely many proposals. For each pair of distinct coexisting labels, the difference of paths after their genealogical separation has a nondegenerate Brownian increment, so it spends zero Lebesgue time at $\pm R$. The compensator of a proposal clock then gives zero probability of a proposal at such a boundary. This argument can be made for all reference pairs before any thinning. Fix a realization with no boundary hit at any proposal between two pre-existing reference labels. There are finitely many such comparisons, so, when the list is nonempty, their minimum margin
\[
 \min_{(\tau,v,w)}\big|\,|Y_v(\tau)-Y_w(\tau)|-R\,\big|
\]
is strictly positive. Matched reference labels differ in position only by the displacement of their matched initial roots: all subsequent Brownian increments and proposal times are identical. These displacements tend to zero uniformly over the finitely many roots. Hence all distance indicators at the finitely many proposals agree for sufficiently large $n$. Induct chronologically: if the label sets agree before a proposal, then the neighbor counts of its parent agree, and the same uniform mark yields the same acceptance decision (or the same rejection); the newborn labels therefore also agree. Source births and immigrations already agree. At time $T$ the accepted labels coincide and their positions converge. This proves the assertion for fixed $R>0$, even if some initial distances equal $R$. Hence the finite-system laws converge in $\X_\vartheta^2$. Write $\pi_T^n,\pi_T$ for the full laws and $\pi_T^{n,\ell},\pi_T^\ell$ for their truncations. With $d_{\rm BL}$ a bounded-Lipschitz metric on the laws induced by the bounded weighted-measure metric,
\begin{align*}
 d_{\rm BL}(\pi_T^n,\pi_T)
 &\leq d_{\rm BL}(\pi_T^n,\pi_T^{n,\ell})+d_{\rm BL}(\pi_T^{n,\ell},\pi_T^\ell)
 +d_{\rm BL}(\pi_T^\ell,\pi_T)\\
 &\leq C_T(u_\ell^n+u_\ell)+d_{\rm BL}(\pi_T^{n,\ell},\pi_T^\ell),
\end{align*}
where $u_\ell^n$ is the initial weighted tail and the second inequality uses \eqref{eq:finiteD}. Let $n\to\infty$ for fixed admissible $\ell$, then $\ell\to\infty$. This proves Feller continuity.
\end{proof}

\section{Existence of invariant measures}\label{sec:existence}
\begin{proposition}\label{prop:existence}
For every $\vartheta\in I$ the system admits an invariant law on $\X_\vartheta^2$ with source marginal $\rho$ or $\rho_1$. For any finite collection of exponents strictly inside $I$ it can be chosen with finite fractional moments of their type 2 exponential sums.
\end{proposition}
\begin{proof}
The map $\mu\mapsto e^{\vartheta x}\mu(dx)$ embeds $\X_\vartheta$ as a closed subset of the space of finite nonnegative measures with its weak topology: a weak limit, after multiplication locally by $e^{-\vartheta x}$, is a vague limit of integer-valued measures, hence is again locally finite and integer-valued. It follows that $\X_\vartheta$ is Polish. Take $\vartheta_-<\vartheta<\vartheta_+$ in $I$. If $S_{\vartheta_-}+S_{\vartheta_+}\leq M$, the weighted mass outside $[-L,L]$ is bounded by
\[
M\big(e^{-(\vartheta-\vartheta_-)L}+e^{-(\vartheta_+-\vartheta)L}\big).
\]
The total weight is bounded by $M$, so these sets are relatively compact by Prokhorov's theorem for finite measures and closed by lower semicontinuity of the two exponential sums. Let $\pi_t=\pi_0\sem_t$ with stationary source and empty type 2, and $K_M=\{\mu:S_{\vartheta_-}(\mu)+S_{\vartheta_+}(\mu)\leq M\}$. By Lemmas \ref{lem:source} and \ref{lem:moment}, for the common $p$ fixed in the exponent convention,
\[
\sup_{t\geq0}\pi_t((K_M\times K_M)^c)
\leq M^{-p}\sup_{t\geq0}\sum_{i=1}^2\sum_{\psi\in\{\vartheta_-,\vartheta_+\}}
\E[S_\psi(\nu_t^{(i)})^p]\leq C M^{-p}.
\]
Thus the time averages $\Pi_T=T^{-1}\int_0^T\pi_0\sem_u\,du$ are tight. Any weak subsequential limit $\Pi$ satisfies, for $F\in C_b$ and $h>0$,
\[
|\Pi_T\sem_h F-\Pi_T F|\leq 2h\|F\|_\infty/T.
\]
For any subsequence $\Pi_{T_n}\Rightarrow\Pi$, Proposition \ref{prop:construct} gives $\Pi_{T_n}\sem_h F\to\Pi\sem_h F$; also $\Pi_{T_n}F\to\Pi F$. Hence $\Pi\sem_h F=\Pi F$ for all $F\in C_b$ and $h>0$. The first marginal remains the prescribed stationary source. Portmanteau and the uniform fractional moment estimates supply the desired moments (for each exponent in $I$ by lower semicontinuity, regardless of the choice of the averaging subsequence). Translates are invariant by translation covariance.
\end{proof}
\begin{remark}[Persistent immigration in the stationary past]
For a two-sided stationary source, the immigrants born before zero, if followed without further births, form a Cox process with conditional spatial intensity
\[
\alpha\int_0^\infty\int p_r^{(-\sqrt2)}(z,x)\nu_{-r}^{(1)}(dz)\,dr\,dx,
\]
where $p_r^{(-\sqrt2)}$ is the Brownian transition density with drift $-\sqrt2$. Local finiteness follows, for $\vartheta\in I$, from the fractional moment bound on $\int_0^\infty e^{-\lambda_\vartheta r} S_\vartheta(\nu_{-r}^{(1)})dr$: split into unit blocks and apply Lemma \ref{lem:source} and subadditivity as in Lemma \ref{lem:moment}. The independent Brownian marking and Poisson mapping theorem justify the conditional intensity. In what follows we only need fresh persistent immigrants born after a coupling attempt begins.
\end{remark}

\section{A dense region of shared immigrants}\label{sec:dense}
Couple two type 2 populations with identical type 1 source and identical immigrant roots. Let $\mathcal I_t^+$ be the population consisting of the persistent trajectories of all immigrant roots born after time zero. By absence of death, these are common to both systems regardless of their same-type reproduction. Write $J_t(x)=\mathcal I_t^+([x-R,x+R])$.
\begin{lemma}[Space-time protection]\label{lem:protect}
Suppose the source starts from $\rho$, $\rho_1$, or a fixed translate of $\rho_1$. Given $m\in\mathbb N$, $v>0$ and $D>0$, put $h=R/4$, $C_j=[-(j+1)h,-jh)$, $j\in\mathbb Z$. For integers $k\geq2$, let $P_{j,k}$ be the number of fresh immigrant roots born by time $k$ whose paths stay in $\overline C_j$ throughout $[k,k+1]$. Define the protection event by the countable intersection
\begin{equation}\label{eq:protect-cells}
G_D=\bigcap_{k\geq2}\ \bigcap_{j:\, jh\geq D+v(k-2)-R-h}\{P_{j,k}\geq m+1\}.
\end{equation}
On $G_D$, $J_t(x)\geq m+1$ for every $t\geq2$ and $x\leq-D-v(t-2)+R$. Moreover, $\PP(G_D^c)\to0$ as $D\to\infty$. For fixed $D$, the probability of a failed cell condition in any block $k\geq2+H$ tends to zero as the integer $H\to\infty$. These bounds are uniform at deterministic restarts with the same stationary source marginal. Each block condition is measurable at its right endpoint: for each countably indexed immigrant the confinement condition is checked on rational times and the endpoints, using continuity of its path.
\end{lemma}
\begin{proof}
Use cells of length $h=R/4$, $C_j=[-(j+1)h,-jh)$, $j\in\mathbb Z$, and their central subintervals of length $h/2$. For a block $[k,k+1]$ with integer $k\geq2$, inspect the source at $k-2$. Its marginal is a decorated Poisson process with center intensity $c_*z e^{-\sqrt2x}dx$ conditional on the stationary mixing parameter $z>0$. We may generate the stationary source by first choosing $z$ and starting it from the corresponding fixed-point law; conditional stationarity follows from \cite{CGS}. This avoids needing to identify a mixing parameter pathwise from the source. The decoration has an atom at zero. Equivalently, one can augment the source marginal at $k-2$ with a conditional sample of its decoration representation and then use independent future source drivers. Choose one distinct particle at each center in the central subinterval of $C_j$.

For each chosen particle require its persistent path to stay within $h/8$ of its position during the next unit interval, require an immigration during that interval, and require the first such immigrant to stay within $h/8$ of its birth position until $k+1$. The last duration is at most three. The two Brownian confinement probabilities (with drift $-\sqrt2$) and the immigration probability are strictly positive. Their product has a lower bound $q>0$ independent of the cell and of $k$. These trials are independent for distinct chosen particles, conditionally on the source configuration enriched by its centers. Use an extra independent uniform mark if needed to thin to probability exactly $q$. Every success supplies an immigrant in $C_j$ throughout $[k,k+1]$. Thus the number of successes has law $\Pois(qc_hz e^{\sqrt2jh})$ conditionally on $z$, with $c_h>0$. The probability of fewer than $m+1$ successes is at most $C_m\exp(-c z e^{\sqrt2jh})$.

For $x\in C_j$, the closed cell $\overline C_j$ lies in $[x-R,x+R]$. If $x\leq-D-v(t-2)+R$ and $t\in[k,k+1]$, then
\[
jh\geq-x-h\geq D+v(t-2)-R-h\geq D+v(k-2)-R-h.
\] Each successful trial above contributes to $P_{j,k}$. Consequently, conditional on $z$,
\[
\PP(G_D^c\mid z)\leq 1\wedge\left(C_m\sum_{k\geq2}\sum_{jh\geq D+v(k-2)-R-h}
 e^{-cz e^{\sqrt2 jh}}\right).
\] For every fixed $z>0$ the resulting double series over $k\geq2$ and those $j$ is finite and tends to zero as $D\to\infty$; its tail in $k$ tends to zero for fixed $D$. For example, the inner geometric-exponential tail is bounded by $C\exp(-c'z e^{\sqrt2(D+v(k-2))})$ once its argument is sufficiently large, by comparison with a geometric series. Independence between time blocks is not needed. Integrate the conditional probability bounds truncated at one over the positive mixing variable and apply dominated convergence. All births used occur after the restart time, as required.
\end{proof}
\begin{remark}
The same construction with any fixed finite time block $[0,T]$, starting the source two units earlier, gives a random finite left boundary beyond which $J_t(x)\geq m$ throughout the block, almost surely. In a two-sided stationary immigrant system the union bound also permits a boundary of order $-(1+\epsilon)\log\log(t+3)/\sqrt2$ eventually. Neither assertion requires a uniform deterministic density bound near the front.
\end{remark}

\section{Synchronization of the interacting populations}\label{sec:sync}
In this section the source is shared, so $D_1=0$. All initial type 2 labels in the two systems may be taken distinct; fresh immigrant roots are shared. Let $D(t)=D_2(t)$ at a fixed $\vartheta\in I$. We retain the local attribution marks from Lemma \ref{lem:disagree}: each discrepant birth is attributed to a single currently exclusive label. A horizontal attribution need not be a particle-genealogical parent. We use only this immediate attribution, without assuming that arbitrary backward chains of horizontal attributions terminate at an initial label. Every exclusive label remains present in exactly one system throughout its lifetime, which is infinite.

\begin{lemma}[Contraction in a dense region]\label{lem:dense}
For an exclusive particle at $y$, suppose that it has at least $m$ common neighbors and that every common particle within distance $R$ of $y$ has at least $m$ common neighbors. Then the rate of weighted births attributed to that exclusive particle, divided by its own exponential weight, is at most
\begin{equation}\label{eq:B}
B_m(\vartheta)= f(m)+2e^{\vartheta R}c_f(m).
\end{equation}
\end{lemma}
\begin{proof}
Its own birth rate is at most $f(m)$. In either of the two diameter-$R$ groups used in Lemma \ref{lem:disagree}, with $k\geq1$ common particles, each has at least $\max(m,k-1)$ common neighbors. By \eqref{eq:attrib} its attributed intensity is at most $\sup_{\ell\geq\max(m,k-1)}\Delta f(\ell)$. Summing over the $k$ parents gives a bound
\[
k\sup_{\ell\geq\max(m,k-1)}\Delta f(\ell)
\leq \sup_{\ell\geq m}(\ell+1)\Delta f(\ell)=c_f(m).
\]
The ratio of the newborn's weight to its attribution parent's weight is at most $e^{\vartheta R}$. Summing both groups and the vertical birth proves \eqref{eq:B}.
\end{proof}
By \eqref{eq:Bass}, $B_m(\vartheta)\to f_\infty<1$. By our choice of $I$ in Section \ref{sec:family}, $(\vartheta-\sqrt2)^2/2<1-f_\infty$ throughout $I$. Then $d+f_\infty=-1+(\vartheta-\sqrt2)^2/2+f_\infty<0$, where $d=\vartheta^2/2-\sqrt2\vartheta$. Choose $m$ sufficiently large that $c=-d-B_m(\vartheta)>0$.  Choose $v\in(0,c/\vartheta)$ and write $\gamma=c-\vartheta v>0$. These choices are fixed throughout the remainder of the proof.

\subsection{The conditioning used in the coupling}
At a deterministic restart, translate time so that it is zero, and retain the natural filtration $(\mathscr F_t)$ of the graphical construction. Let $\mathscr G_{\rm ext}$ contain the future source evolution (including its immigration schedule) and the Brownian trajectories of fresh persistent immigrant roots, but no type 2 reproduction marks. The event $G_D$ is $\mathscr G_{\rm ext}$-measurable. These roots are always common, which is why the construction reveals only fresh immigrants, not the future of existing exclusive labels. The following lemma makes precise the conditional stochastic calculus used below.

\begin{technicallemma}[Conditional drivers and weighted compensators]\label{lem:conditional}
Assume the source is shared. At a deterministic restart let $F$ be any past-measurable finite subset of the initial exclusive type 2 labels. For a finite horizon $T_0$, let $\mathscr G_F$ enlarge $\mathscr G_{\rm ext}$ by the Brownian increments on $[0,T_0]$ of these selected labels, and use either $\mathscr G_F$ on $[0,T_0]$ or $\mathscr G_{\rm ext}$ alone on arbitrary finite horizons. In the corresponding initially enlarged filtration, all type 2 proposal measures and attribution marks retain their compensators, and all unrevealed type 2 Brownian drivers remain Brownian. In particular the following statements hold under the regular conditional laws given the restart history and the revealed variables, for almost every such realization.

Let $V_t=\sum_{w\in\Delta_t^{(2)}\setminus F}e^{\vartheta Y_w(t)}$ and let $A_F,A_O$ denote cumulative weighted discrepant births attributed respectively to $F$ and to exclusive labels outside $F$. With $K_\vartheta=1+2c_f(0)e^{\vartheta R}$ and $K=1+2c_f(0)$, there is a continuous local martingale $M^{\rm B}$ such that
\begin{equation}\label{eq:conditionalV}
V_t=V_0+M_t^{\rm B}+d\int_0^t V_{s-}\,ds+A_F(t)+A_O(t).
\end{equation}
The count $N_F$ of births attributed to $F$ has predictable intensity $\ell_F\leq K|F|$. The nonnegative weighted birth sums have absolutely continuous compensators with respective densities $a_F,a_O$ satisfying
\begin{equation}\label{eq:conditionalA}
a_F(t)\leq K_\vartheta\sum_{w\in F}e^{\vartheta Y_w(t)},\qquad
a_O(t)\leq K_\vartheta V_{t-}.
\end{equation}
With $F=\varnothing$ and only $\mathscr G_{\rm ext}$ revealed, the same statement applies to the whole disagreement weight, with the sharper intensity bound of Lemma \ref{lem:dense} whenever its hypotheses hold for all exclusive labels.
\end{technicallemma}
\begin{proof}
Condition first on the natural restart history, which fixes the active initial labels and the selection $F$. By the deterministic restart property the unused increments have product law. Separate the future drivers into the source and immigration clocks and positions, the Brownian drivers assigned to immigrant roots, the Brownian increments of $F$ up to $T_0$, and the remaining type 2 Brownian and marked proposal drivers. The labels of fresh immigrant roots and their activation times are determined by the source and its immigration clocks alone; the choice does not involve any type 2 reproduction proposal or any Brownian driver of a non-immigrant newborn. Conditional on the source and its schedule, the set of revealed immigrant Brownian paths is therefore a fixed subcollection of independent drivers, disjoint from $F$. Write $\mathcal U$ for the remaining future drivers. Conditional on $\mathscr F_0$, the source and immigration schedule fix the set of revealed fresh-root labels; their drivers and the selected $F$ drivers are independent of the drivers in $\mathcal U$. More precisely, for any finite list of unrevealed drivers $U_1,\ldots,U_n$ indexed after this selection and bounded measurable test functions $g_j$, under the conditional law,
\[
\E\left[\prod_{j=1}^n g_j(U_j)\,\middle|\,\mathscr F_0,\mathscr G_F\right]
=\prod_{j=1}^n\int g_j(u)\,\mathsf P_j(du),
\]
where $\mathsf P_j$ is the original law of the future increments of driver $j$. For $\mathscr G_{\rm ext}$ alone omit the revelation of the $F$ paths. The identity follows first on cylinder sets from the product law at restart and then by a monotone class argument. In particular, conditional on $\mathscr F_0$, the revealed external data are independent of all future type 2 proposal clocks and their marks. This is a conditional independence statement at the restart, not an independence assertion involving the initial configuration. Write $\mathscr G$ for either $\mathscr G_{\rm ext}$ or $\mathscr G_F$ on its specified horizon. If $N_w(ds,du,dj)$ is the unit-rate marked reproduction proposal measure of a terminal label, with acceptance and attribution marks $u,j\in[0,1]$, then the raw driver has compensator $ds\,du\,dj$ in $(\mathscr F_t\vee\mathscr G)_{t\geq0}$ on that horizon. For actual proposals one multiplies the integrand by the predictable indicator of activation before $s$. Explicitly, for every nonnegative predictable $K_w$ on that horizon,
\[
 \E\left[\int K_w\,dN_w\,\middle|\,\mathscr F_0,\mathscr G\right]
 =\E\left[\int K_w(s,u,j)\,ds\,du\,dj\,\middle|\,\mathscr F_0,\mathscr G\right].
\]
The identity follows from the independent increments of the unrevealed drivers under the conditional product law, first for simple predictable integrands and then by monotone approximation. The interacting configurations are adapted to the enlarged filtration since they were already adapted before enlargement. For any exclusive label outside $F$ its Brownian driver is unrevealed, including when a previously absent label becomes exclusive at a birth. All drivers of fresh immigrant roots are excluded from the Brownian sum of exclusive labels, since these roots are shared. This establishes the conditional Brownian and Poisson assertions without conditioning on any acceptance decision. Auxiliary revelation is used only for the estimates; it does not change the natural filtration at later restarts.

For the compensators, evaluate the local counts and label sets immediately before a proposal, with the continuous positions of existing labels. This produces predictable integrands, including the distance indicators, since continuous adapted trajectories are predictable. The estimate \eqref{eq:attrib} and the two-group argument give the attributed rates in \eqref{eq:conditionalA}, as well as the unweighted bound for $N_F$. For countably many proposal measures, their compensators are obtained by summing the predictable integrals; Tonelli applies to the nonnegative integrands. To see the required finiteness under the conditional law, Technical Lemma \ref{lem:reservoir} gives $\mathcal R_T<\infty$ almost surely for each finite horizon $T$, with the union of the initial labels as reference roots. This probability-one event remains true under almost every conditional law, by disintegration. In particular, the total weighted compensator on $[0,T]$ is bounded by $K_\vartheta T\mathcal R_T$, and the Brownian quadratic variation integral is bounded by $\vartheta^2T\mathcal R_T^2$. No conditional expectation of $\mathcal R_T$ is needed.

Apply Technical Lemma \ref{lem:summation} with
\[
h_w(s)=\vartheta\ind_{\{w\in\Delta_{s-}^{(2)}\setminus F\}}e^{\vartheta Y_w(s)},
\qquad C(t)=\int_0^t(a_F+a_O)(s)\,ds.
\]
The integrands are set to zero before activation. Its hypotheses follow from the preceding bounds under almost every conditional law. The count $N_F$ is locally finite by its bounded intensity. Applying It\^o's formula label by label and passing to the localized sums gives \eqref{eq:conditionalV}; the uncompensated weight sums and time integrals converge uniformly by the reservoir bound. With $F=\varnothing$, this gives the entire disagreement weight. The bound of Lemma \ref{lem:dense} is pointwise and so remains valid under the conditional law.
\end{proof}

\begin{lemma}[Barrier estimate]\label{lem:barrier}
On a realization of $\mathscr G_{\rm ext}$ in $G_D$, suppose that at time two $D(2)\leq\varepsilon_D$, where $\varepsilon_D=\frac14 e^{-\vartheta D}$. Define
\[
b(t)=-D-v(t-2),\qquad
\tau=\inf\{t\geq2:\exists w\in\Delta_t^{(2)}:Y_w(t)\geq b(t)\}.
\]
Then, conditionally on the state and the graphical history at time two together with $\mathscr G_{\rm ext}$,
\begin{equation}\label{eq:cross}
\PP(\tau<\infty\mid\mathscr F_2,\mathscr G_{\rm ext})\leq\tfrac14,\qquad
\PP(2+H\leq\tau<\infty\mid\mathscr F_2,\mathscr G_{\rm ext})
\leq\tfrac14 e^{-\gamma H}.
\end{equation}
\end{lemma}
\begin{proof}
For each $w\in\Delta_2^{(2)}$,
\[
e^{\vartheta Y_w(2)}\leq D(2)\leq\tfrac14e^{-\vartheta D}
<e^{\vartheta b(2)}.
\]
Thus all exclusive labels start strictly below the barrier. Before the first crossing, the condition $G_D$ implies the hypotheses of Lemma \ref{lem:dense} for every exclusive label. Indeed, the guaranteed immigrants provide at least $m+1$ neighbors at each relevant position, including positions within $R$ of the exclusive label; subtracting the common particle itself costs at most one. Under the conditional law of Technical Lemma \ref{lem:conditional} with $F=\varnothing$, the drift of $D$ up to the crossing is therefore at most $-cD$. The localized decomposition in that lemma and Fatou's lemma show that
\[
W_t=e^{c((t\wedge\tau)-2)}D(t\wedge\tau),\qquad t\geq2,
\]
is a nonnegative supermartingale. Use the full pre-crossing rates, including a possible horizontal birth that crosses the barrier. A crossing occurs either continuously or at a birth; the finite-horizon local reservoir ensures that the crossing set is attained whenever nonempty (one may also use slightly lower barriers and take limits). At a finite crossing time,
\[
W_\tau\geq e^{-\vartheta D}e^{\gamma(\tau-2)}.
\]
The maximal inequality, under the conditional law and for $H\geq0$, yields
\[
\PP(2+H\leq\tau<\infty\mid\mathscr F_2,\mathscr G_{\rm ext})
\leq D(2)e^{\vartheta D-\gamma H}\leq\tfrac14e^{-\gamma H}.
\]
Taking $H=0$ gives the first assertion of \eqref{eq:cross}.
\end{proof}

\begin{figure}[tbp]
\centering
\begin{tikzpicture}[x=1cm,y=1cm,font=\small]
  \fill[bbmshared!9] (0,0)--(9.9,0)--(9.9,1.75)--(0,4.1)--cycle;
  \fill[bbmshared!16] (0,3.38)--(9.9,1.03)--(9.9,1.75)--(0,4.1)--cycle;
  \draw[bbmaxis] (0,0)--(10.3,0) node[right] {$t$};
  \draw[bbmaxis] (0,0)--(0,5.05) node[above] {$y$};
  \draw[black!65,densely dashed,line width=.9pt] (0,3.38)--(9.9,1.03);
  \draw[bbmshared,line width=.85pt] (0,4.1)--(9.9,1.75);
  \node[below] at (0,0) {$2$};
  \draw[black!70] (-.10,3.38)--(.10,3.38);
  \node[anchor=east] at (-.13,3.38) {$-D$};
  \draw[bbmshared] (-.10,4.1)--(.10,4.1);
  \node[anchor=east,text=bbmshared] at (-.13,4.1) {$-D+R$};
  \node[fill=white,inner sep=2pt,text=bbmshared,rotate=-13.36] at (7.0,2.438) {$b(t)+R$};
  \node[fill=white,inner sep=2pt,rotate=-13.36] at (6.95,1.73) {$b(t)=-D-v(t-2)$};
  \foreach \x/\y in {.22/3.02,1.75/2.63,3.25/2.27,4.8/1.94,6.35/1.52,7.9/1.17}{
    \draw[bbmcommon] (\x,\y)--++(.21,.10)--++(.21,-.19)--++(.22,.08)--++(.23,-.13)--++(.24,.06);
  }
  \foreach \x/\y in {.35/1.55,2.0/1.14,3.6/.94,5.25/.62,7.2/.46,8.5/.24}{
    \draw[bbmcommon] (\x,\y)--++(.20,.12)--++(.21,-.13)--++(.21,.06)--++(.22,-.09);
  }
  \draw[bbmdisc] (0,2.18)--(.7,2.39)--(1.36,2.02)--(2.07,2.25)--(2.77,1.84)--(3.48,1.97)--(4.18,1.42)--(4.87,1.65)--(5.55,1.1)--(6.27,1.21)--(6.98,.83)--(7.68,.99)--(8.42,.61)--(9.14,.72)--(9.9,.45);
  \draw[bbmdisc] (0,.81)--(.72,.98)--(1.42,.67)--(2.08,.87)--(2.78,.60)--(3.48,.78)--(4.18,.48)--(4.88,.61)--(5.58,.35)--(6.28,.49)--(6.98,.25)--(7.7,.35)--(8.42,.14)--(9.14,.23)--(9.9,.12);
  \node[align=center] at (5.15,4.35) {Agreement on $[b(t),\infty)$\\on the event $\{\tau=\infty\}$};
  \draw[<->,black!75,thin] (2.35,{3.38-2.35*2.35/9.9})--(2.35,{4.1-2.35*2.35/9.9}) node[midway,right,fill=white,inner sep=1pt] {$R$};
  \draw[bbmcommon] (.35,-.65)--(1.05,-.65); \node[anchor=west,font=\footnotesize] at (1.13,-.65) {Shared immigrant roots};
  \draw[bbmdisc] (5.95,-.65)--(6.65,-.65); \node[anchor=west,font=\footnotesize] at (6.73,-.65) {Exclusive labels};
  \fill[bbmshared!12] (.35,-1.13) rectangle (1.05,-.89);
  \node[anchor=west,font=\footnotesize] at (1.13,-1.01) {Protected region: $J_t(y)\geq m+1$ on $G_D$};
\end{tikzpicture}
\caption{The moving barrier of Lemma~\ref{lem:barrier} in the critical frame, after a restart. On $G_D$, the neighborhood count of shared immigrant roots is at least $m+1$ for every $y\leq b(t)+R$. The margin $R$ ensures protection also for the neighbors of an exclusive particle below $b(t)$. If the small-weight condition holds and no crossing occurs, all exclusive labels remain strictly below $b(t)$, and the two systems agree above it. Only a few path fragments are drawn schematically; the density and trajectories are not simulated. AI-assisted LaTeX/TikZ schematic.}
\label{fig:barrier}
\end{figure}
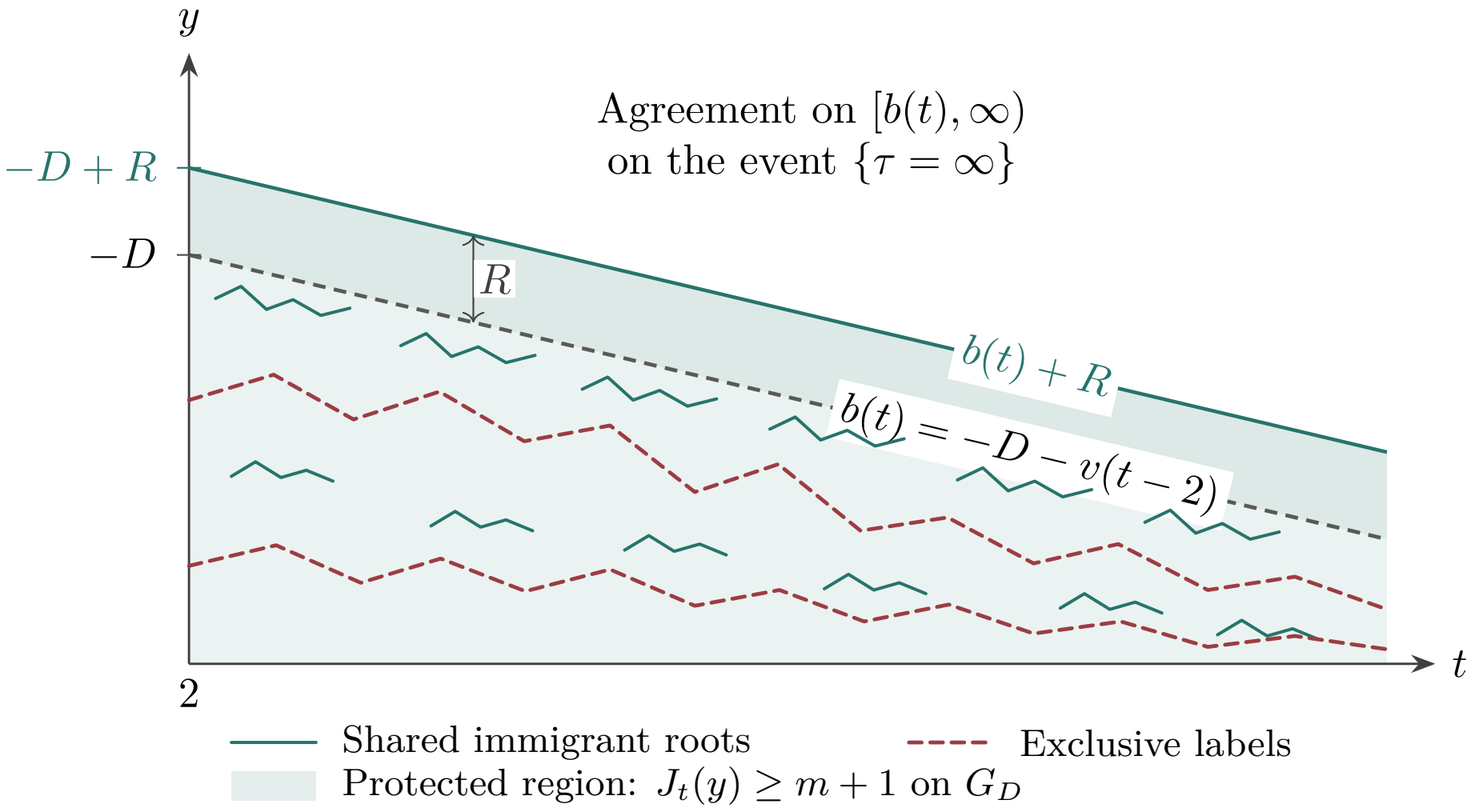

The role of the spatial margin $R$ in the protection event is illustrated in Figure~\ref{fig:barrier}.

\begin{lemma}[A successful coupling attempt]\label{lem:attempt}
Let the shared source at time zero have a stationary marginal as in Lemma \ref{lem:protect}. Suppose the two initial type 2 laws range over a tight family in $\X_\vartheta$. For any $\delta>0$ there exist $D,\ell,M<\infty$ and $p_{\rm suc}>0$, independent of the particular initial joint law in that family, and a set of good restart states with probability at least $1-\delta$, such that the conditional probability of the event
\begin{equation}\label{eq:C}
C_0=\{D(2)\leq\varepsilon_D\}\cap G_D\cap\{\tau=\infty\}
\end{equation}
is at least $p_{\rm suc}$ on those states. Here and below $\tau$ uses the barrier in Lemma \ref{lem:barrier}. The same constants work at any deterministic restart with the same marginal tightness and source law.
\end{lemma}
\begin{proof}
Write $q_D(\mu_1)=\PP(G_D\mid\nu_0^{(1)}=\mu_1)$. The external construction of $G_D$ uses only future source drivers and fresh immigrants. By Lemma \ref{lem:protect}, $\E[1-q_D(\nu_0^{(1)})]\to0$ as $D\to\infty$. Choose $D$ so that $q_D\geq1/2$ except on an event of probability at most $\delta/2$.

Separate the initial discrepancies into the finite set $F=\{w\in\Delta_0^{(2)}:Y_w(0)\geq-\ell\}$ and its complement in $\Delta_0^{(2)}$. Define
\[
V_t=\sum_{w\in\Delta_t^{(2)}\setminus F}e^{\vartheta Y_w(t)}.
\]
Here $F$ denotes the same fixed set of initial labels at every time. In particular $V_0$ is precisely the initial left-tail disagreement weight. This definition includes every newly born discrepancy, irrespective of its attribution history. For a compact set of weighted configurations, the total mass is bounded and left weighted tails vanish uniformly. Thus tightness allows us to choose $M,\ell$ so that, except on an event of probability at most $\delta/2$,
\begin{equation}\label{eq:good}
D(0)\leq M,\qquad V_0\leq\varepsilon_D/(4C_2),
\end{equation}
where $C_2=e^{2b_0}$ and $b_0=d+1+2c_f(0) e^{\vartheta R}$ are the constants of the weighted discrepancy estimate. The good states satisfy both \eqref{eq:good} and $q_D\geq1/2$. In particular $|F|\leq N_*:=\lceil Me^{\vartheta \ell}\rceil$, and every position in $F$ is at most $(\log M)/\vartheta$ (take $M\geq1$).

We now prove a uniform positive probability of $D(2)\leq\varepsilon_D$ conditional on $\mathscr G_{\rm ext}$, including on realizations in $G_D$. Let $\mathcal R_F$ be an event on which all the initial $F$ particles have at time two sufficiently negative positions that their total weight is at most $\varepsilon_D/2$. For example, choose a fixed $b_*$ with $N_*e^{\vartheta b_*}\leq\varepsilon_D/2$ and require every such position to be at most $b_*$. The displacements are independent $N(-2\sqrt2,2)$ variables conditional on $\mathscr G_{\rm ext}$ and $\mathscr F_0$. With $y_*=(\log M)/\vartheta$ and $\Phi$ the standard normal distribution function, we obtain
\[
\PP(\mathcal R_F\mid\mathscr G_{\rm ext},\mathscr F_0)
\geq\left[\Phi\left(\frac{b_*-y_*+2\sqrt2}{\sqrt2}\right)\right]^{N_*}=:p_*>0.
\]
The empty $F$ case has probability one.

In addition to $\mathscr G_{\rm ext}$, temporarily reveal the Brownian paths on $[0,2]$ of the initial $F$ labels, without revealing any type 2 reproduction clocks. Consider the counting process $N_F(t)$ of births of discrepancies attributed \emph{directly} to these initial labels, not to their descendants. Its predictable intensity $\ell_F(t)$ is at most $K|F|$, with $K=1+2c_f(0)$, by \eqref{eq:attrib} and the two-group bound. Under this enlarged conditional law all relevant proposal intensities are unchanged. Define
\begin{equation}\label{eq:likelihood}
\Lambda_t=\ind_{\{N_F(t)=0\}}\exp\left(\int_0^t\ell_F(s)ds\right),\quad 0\leq t\leq2.
\end{equation}
The intensity is predictable: use the configurations immediately before a proposal and the continuous positions of existing particles. The counting process is simple, since the countable collection of independent Poisson clocks has almost surely no simultaneous distinct proposal times. Hence
\[
d\Lambda_t=-\Lambda_{t-}(dN_F(t)-\ell_F(t)dt).
\]
All expectations in the next paragraph are under the conditional law in which the restart state, $\mathscr G_{\rm ext}$, and the initial $F$ paths on $[0,2]$ are fixed. The bound $\Lambda_t\leq e^{2K|F|}$ makes this local martingale a true martingale with $\E \Lambda_t=1$.

For the product argument let $A_F(t)$ and $A_O(t)$ be the cumulative birth-position weights of discrepant births attributed directly to labels in $F$ and to labels outside $F$, respectively. Their jumps add to the weight $V_t$; between births the weights evolve by Brownian motion. Under the enlarged conditional law all exclusive labels outside $F$ have unrevealed Brownian increments, including newborn exclusive labels. Therefore
\[
dV_t=dM_t^{\mathrm{B}}+d_\vartheta V_{t-}\,dt+dA_F(t)+dA_O(t),
\]
where $d_\vartheta=d=\vartheta^2/2-\sqrt2\vartheta$ and $M^{\mathrm{B}}$ is a continuous local martingale. The compensator of $A_O$ is absolutely continuous, say $a_O(t)dt$, with
\[
a_O(t)\leq(1+2c_f(0) e^{\vartheta R})V_{t-}.
\]
This is the per-label weighted attribution bound of Lemma \ref{lem:disagree}, summed over all currently exclusive labels outside $F$. No assertion about their ultimate attribution ancestors is needed.

These decompositions and the martingale assertions, under the conditional law with the $F$ paths revealed up to time two, follow from Technical Lemma \ref{lem:conditional} with $T_0=2$. In particular $A_O-\int_0^\cdot a_O(s)ds$ is a local martingale. The reference supremum is used only to prove finiteness of the adapted stopping integrals, not as an anticipative stopping rule.

The process $\Lambda$ has finite variation on compact intervals and jumps only at the first $F$-attributed birth, when it jumps from $\Lambda_{t-}$ to zero. At that birth, the increase of $V$ is exactly its newborn weight. Before the first such birth $A_F$ has no jumps, and afterwards $\Lambda_{t-}=0$. Consequently the pathwise covariation identity is
\begin{equation}\label{eq:crossproduct}
d[\Lambda,V]_t=-\Lambda_{t-}\,dA_F(t).
\end{equation}
The integration-by-parts formula cancels the entire $F$-birth term:
\[
d(\Lambda_tV_t)=\Lambda_{t-}dM_t^{\mathrm{B}}+V_{t-}d\Lambda_t
+d_\vartheta \Lambda_{t-}V_{t-}\,dt+\Lambda_{t-}dA_O(t).
\]
The predictable drift of the right-hand side is at most $b_0 \Lambda_{t-}V_{t-}\,dt$. Thus $U_t=e^{-b_0t}\Lambda_tV_t$ is a nonnegative local supermartingale and hence a supermartingale by conditional Fatou. In particular,
\begin{equation}\label{eq:product}
\E[\Lambda_2V_2]\leq e^{2b_0}V_0=C_2V_0.
\end{equation}
This argument requires neither a change-of-measure theorem for infinitely many channels nor the termination of backward horizontal attribution chains. By $\E \Lambda_2=1$, the support of $\Lambda_2$ on $\{N_F(2)=0\}$, and the good-state bound \eqref{eq:good},
\begin{align*}
\E[\Lambda_2\ind_{\{V_2\leq\varepsilon_D/2\}}]
&\geq1-\frac{2}{\varepsilon_D}\E[\Lambda_2V_2]\geq\frac12,\\
\PP(N_F(2)=0,\ V_2\leq\varepsilon_D/2)
&\geq\frac12 e^{-2KN_*}.
\end{align*}
By definition $D(2)=V_2+\sum_{w\in F}e^{\vartheta Y_w(2)}$, since initial exclusive labels persist. Thus on $\mathcal R_F$ the last event implies $D(2)\leq\varepsilon_D$. Integrating over the initial $F$ paths (which were revealed only up to time two) gives
\begin{equation}\label{eq:small}
\PP(D(2)\leq\varepsilon_D\mid\mathscr G_{\rm ext},\mathscr F_0)\geq \tfrac12 p_* e^{-2KN_*}.
\end{equation}
This bound is uniform over the favorable external realizations. No independence between the Brownian retreat and the tail weight has been assumed.

On $G_D$, apply Lemma \ref{lem:barrier} after time two. The external information $\mathscr G_{\rm ext}$ is unchanged, and the auxiliary likelihood is not used after time two. The conditional probability of no crossing is at least $3/4$ if the weight is small. On good restart states the tower property gives
\begin{align*}
\PP(C_0\mid\mathscr F_0)
&\geq\tfrac34\E\left[\ind_{G_D}\PP(D(2)\leq\varepsilon_D\mid\mathscr G_{\rm ext},\mathscr F_0)\mid\mathscr F_0\right]\\
&\geq\tfrac38 p_* e^{-2KN_*}q_D(\nu_0^{(1)})\geq\tfrac3{16}p_*e^{-2KN_*}=:p_{\rm suc}>0.
\end{align*}
\end{proof}

\subsection{Repeated attempts and uniform attraction}
\begin{proposition}[Local synchronization and uniform attraction]\label{prop:sync}
Consider coupled systems sharing the same stationary source with marginal $\rho$ or $\rho_1$ (or a fixed translate). Suppose that the two type 2 marginal laws are uniformly tight in $\X_\vartheta$ over all deterministic times, and, for the uniform assertion, over a family of initial joint laws. Then for each pair of systems, almost surely, for every $A>0$ there exists $T_A<\infty$ such that their configurations agree on $[-A,\infty)$ at every $t\geq T_A$. Moreover,
\begin{equation}\label{eq:attract}
\lim_{t\to\infty}\sup_{\text{initial laws in the family}}\PP(\exists w\in\Delta_t^{(2)}:\ Y_w(t)\geq-A)=0.
\end{equation}
\end{proposition}
\begin{proof}
At a deterministic restart time $s$, use only fresh immigrant roots born after $s$ for the barrier construction, and take the current exclusive labels as the initial discrepancies. Let $C_s$ be the event of \eqref{eq:C} with the origin shifted to $s$. For integer $H\geq1$, let $C_s^H$ require small weight at $s+2$, all the cell conditions of \eqref{eq:protect-cells} for the first $H$ complete blocks after $s+2$, and no crossing on $[s+2,s+2+H]$. These finite-window events are measurable at $s+2+H$. In particular no future conditioning used to estimate their probability is incorporated into the block filtration. From Lemma \ref{lem:protect}, the probability of a failed cell condition in any subsequent block is at most $r_H\to0$, uniformly in deterministic $s$ and in the family of laws. If the full protection holds, a later crossing after $H$ on the small-weight event is bounded using Lemma \ref{lem:barrier}, conditionally on the external information and the state at $s+2$. Therefore
\begin{equation}\label{eq:late}
\sup_s\PP(C_s^H\setminus C_s)\leq r_H+\tfrac14e^{-\gamma H},
\end{equation}
with the same uniformity over initial laws. This estimate concerns unconditional late-failure probabilities; no independence between attempts is asserted.

For any $\delta>0$, Lemma \ref{lem:attempt} gives $p_{\rm suc}>0$ and good states of probability at least $1-\delta$ at each deterministic restart, on which $\PP(C_s\mid\mathscr F_s)\geq p_{\rm suc}$. Since $C_s\subset C_s^H$, the same conditional bound applies to the finite-window event. Make $k$ attempts at $s_j=j(H+2)$, $0\leq j<k$. The expected number of bad restart states is at most $k\delta$, so the probability of more than half being bad is at most $2\delta$. Let $G_j$ denote the good-state event at $s_j$ and $g_j=\sum_{i<j}\ind_{G_i}$. Define
\[
Z_j=(1-p_{\rm suc})^{-g_j}\prod_{i<j}\ind_{(C_{s_i}^H)^c}.
\]
Since $G_j\in\mathscr F_{s_j}$ and $C_{s_j}^H\in\mathscr F_{s_{j+1}}$,
\[
\E[Z_{j+1}\mid\mathscr F_{s_j}]
=Z_j(1-p_{\rm suc})^{-\ind_{G_j}}\PP((C_{s_j}^H)^c\mid\mathscr F_{s_j})\leq Z_j.
\]
In particular $\E Z_k\leq1$. Thus the probability that all attempts fail on their finite windows and at least $\lfloor k/2\rfloor$ are good is at most $(1-p_{\rm suc})^{\lfloor k/2\rfloor}$. Combining this with \eqref{eq:late},
\begin{equation}\label{eq:repeat}
\PP(\cap_{j<k} C_{s_j}^c)\leq2\delta+(1-p_{\rm suc})^{\lfloor k/2\rfloor}+k(r_H+e^{-\gamma H}/4).
\end{equation}
First choose $\delta$, then $k$, then $H$. The right side can be made arbitrarily small. A successful $C_s$ gives no discrepancy to the right of $-D-v(t-s-2)$ for every $t\geq s+2$. Hence for a fixed pair the probability of eventual agreement in every right half-line is one, by taking the arbitrary error in \eqref{eq:repeat} to zero and intersecting over integer $A$. For uniform convergence at time $t$, use the same finite $k,H$ independent of the initial law; for $t$ larger than $s_{k-1}+2+\max(0,(A-D)/v)+1$, any of the successful attempts ensures agreement on $[-A,\infty)$. This proves \eqref{eq:attract}.
\end{proof}

\begin{remark}[Why a global first-moment contraction is not used]
For the admissible example $f(n)=(1+\kappa n)^{-1}$, $\kappa>0$, if a single exclusive label lies at zero and the only common particles lie at $-3R/4$ and $3R/4$, its vertical birth rate plus the horizontal discrepancy rates are $(1+2\kappa)^{-1}+2\kappa/(1+\kappa)>1$. A uniformly subcritical instantaneous bound for the number of discrepancies is therefore false. The protection construction and positive-probability retreat avoid such a bound. Also, removing particles does not in general preserve an inclusion order between interacting populations.
\end{remark}

\section{Uniqueness and identification of the extremal limit}\label{sec:limit}
\begin{proof}[Uniqueness and attraction]
Fix a stationary source marginal $\rho$ or $\rho_1$. Let $\Pi,\widetilde\Pi$ be invariant laws on $\X_\vartheta^2$ with this marginal. Sample a shared initial source and conditionally sample the two type 2 configurations from their respective regular conditional laws. Use the common graphical coupling from Proposition \ref{prop:construct}. Since both marginal processes are stationary, their laws at all deterministic times are tight. Proposition \ref{prop:sync} gives local agreement with probability tending to one. The first coordinates already agree. For a bounded continuous cylindrical function depending only on restrictions to a fixed bounded spatial region, the expectation difference tends to zero; invariance identifies this difference with $\Pi(F)-\widetilde\Pi(F)$. Such functions determine the point process law. The Borel sigma field of the weighted topology agrees with the vague Borel sigma field restricted to $\X_\vartheta$ (the weight sum is a measurable increasing limit of compactly supported integrals). Hence $\Pi=\widetilde\Pi$ as measures on this space. Existence was proved in Proposition \ref{prop:existence}.

In particular, for any family of initial joint laws with the same source marginal and a uniform bound on the fractional moments of $S_{\vartheta_-}$ and $S_{\vartheta_+}$ for the type 2 configuration, where $\vartheta_-<\vartheta<\vartheta_+$ lie in $I$, Lemma \ref{lem:moment} gives uniform tightness of their trajectories at deterministic times. Couple each with the invariant law. Proposition \ref{prop:sync} then gives uniform local attraction to the invariant law for this family.
\end{proof}
\begin{proof}[Unmarked convergence and the shift identity in Theorem \ref{th:main}]
Let $\pi_t=\law(\calE_t^{(1)},\calE_t^{(2)})$. Lemmas \ref{lem:source} and \ref{lem:moment} at exponents on either side of $\vartheta$ imply tightness of $(\pi_t)_{t\geq0}$ in $\X_\vartheta^2$, by the compactness argument of Proposition \ref{prop:existence}. In particular the first marginal converges in this weighted topology to $\rho$, since its vague limit is known and every weighted subsequential limit has that same vague law.

For fixed $h>0$ and $t\geq1$, translation covariance gives the exact identity
\begin{equation}\label{eq:asymptotic}
\pi_{t+h}=\trans_{\delta(t,h)}(\pi_t\sem_h),\qquad
\delta(t,h)=\frac{3}{2\sqrt2}\log(1+h/t).
\end{equation}
Here $\sem_h$ evolves in the homogeneous frame and $\trans$ acts by push-forward of the law. This identity holds because the rates depend only on particle separations. Translation is jointly continuous in $\X_\vartheta$: it translates the weighted finite measure and multiplies its mass by $e^{\vartheta a}$.

Consider a subsequence $t_n\to\infty$ with $\pi_{t_n}\Rightarrow\pi_*$. For each positive integer $L$, pass to a further subsequence so that $\pi_{t_n-L}\Rightarrow\mu_L$. Each $\mu_L$ has first marginal $\rho$. As $\delta(t_n-L,L)\to0$, Feller continuity, joint continuity of translations and \eqref{eq:asymptotic} give
\begin{equation}\label{eq:backward}
\pi_*=\mu_L\sem_L.
\end{equation}
The subsequences may depend on $L$, which does not affect the identity. By Portmanteau, the laws $\mu_L$ inherit uniform fractional moment bounds at $\vartheta_-$ and $\vartheta_+$ from the original process. Their future trajectories in the homogeneous frame remain uniformly tight by Lemma \ref{lem:moment}. Apply the uniform attraction proved above to this family of initial laws and the invariant $\Pi_\rho$. For any bounded local cylindrical function $F$,
\[
\lim_{L\to\infty}\mu_L\sem_L F=\Pi_\rho F.
\]
The left side equals $\pi_*F$ by \eqref{eq:backward}. This identifies every weighted subsequential limit with $\Pi_\rho$, proving \eqref{eq:joint}. Notice that uniqueness of an invariant law alone would not have justified this step; the uniform attraction estimate is essential.

For the random-shift identity, let $(\mathcal S^\circ,\mathcal Q_{\alpha,f,R})\sim\Pi_1$ be sampled independently of a variable with the derivative martingale law. Conditional on $Z_\infty=z$, translate both configurations by $(\log z)/\sqrt2$. Translation covariance implies the resulting conditional law is invariant. Its mixture is invariant with source marginal $\rho$, and has finite $S_\vartheta$ almost surely because $0<Z_\infty<\infty$ almost surely. By the just-proved uniqueness, the mixture equals $\Pi_\rho$. This proves the shift identity at the level of laws. We next strengthen the identification to stable convergence with the original derivative martingale.

Finally, the maximum map is continuous on nonempty configurations in $\X_\vartheta$ (vague convergence ensures convergence from below, and weak convergence of the weighted measures prevents points escaping to $+\infty$). The limiting type 2 configuration is nonempty almost surely: in a stationary joint process its count is nondecreasing along persistent labels, and starting from a nonempty source, a persistent source line produces an immigrant before time $L$ with probability $1-e^{-\alpha L}$. By invariance $\PP(\nu_0^{(2)}=0)\leq e^{-\alpha L}$ for each $L$, hence zero. Its maximum is finite since $S_\vartheta<\infty$. The continuous mapping theorem and \eqref{eq:shift} yield the stated maximum law.
\end{proof}

\subsection{Stable convergence}\label{sec:stable-limit}
Write $\boldsymbol{\calE}_t=(\calE_t^{(1)},\calE_t^{(2)})$ and let $\mathscr F_\infty=\sigma(\bigcup_{s\geq0}\mathscr F_s)$, where $\mathscr F_s$ is the usual natural graphical filtration of the original process. For $z>0$ put
\[
 \rho_z=\trans_{\log z/\sqrt2}\rho_1,\qquad
 \Pi_z=\trans_{\log z/\sqrt2}\Pi_1.
\]
For any probability law $\chi$ on $(0,\infty)$ set $\rho_\chi=\int\rho_z\chi(dz)$ and $\Pi_\chi=\int\Pi_z\chi(dz)$. The latter is invariant by translation covariance and has source marginal $\rho_\chi$. The synchronization estimate extends to this marginal without a moment assumption on $\chi$: in Lemma \ref{lem:protect}, first condition on $z$, then integrate the bound, capped by one, against $\chi(dz)$. Dominated convergence gives both the protection and late-failure bounds for this fixed mixture. The proofs of Lemma \ref{lem:attempt} and Proposition \ref{prop:sync} use only these bounds, the shared source, and tightness of the terminal populations. They therefore give uniqueness and uniform local attraction for $\rho_\chi$ under the same tightness hypothesis.

Fix $s\geq0$ and $A\in\mathscr F_s$ with $\PP(A)>0$. Let $\PP_A=\PP(\cdot\mid A)$ and $\chi_A=\law(Z_\infty\mid A)$. Conditional on $\mathscr F_s$, the source has independent descendant BBMs, and for $t>s$,
\[
 \calE_t^{(1)}=\sum_{u\in\N_s^{(1)}}
 \trans_{X_u(s)+m_{t-s}-m_t}\calE_{t-s}^{(1,u)}.
\]
Here the shifted descendant processes start at zero. The displacement in each translation tends to $X_u(s)-\sqrt2s$. The classical extremal-process theorem \cite{ABK,ABBS} and the source moment bounds at exponents on either side of $\vartheta$ give convergence of each independent subtree in $\X_\vartheta$. The sum contains finitely many terms almost surely. By the Poisson superposition formula, the conditional limiting source is a mixture with random center-intensity multiplier $\sum_{u\in\N_s^{(1)}}e^{\sqrt2X_u(s)-2s}Z_\infty^{(u)}$, where the $Z_\infty^{(u)}$ have the derivative martingale law and are conditionally independent. This multiplier has the conditional law of $Z_\infty$: indeed, writing $W_r^{(u)}$ for the critical additive martingale of the subtree, one has
\[
 Z_{s+r}=\sum_{u\in\N_s^{(1)}}e^{\sqrt2X_u(s)-2s}
 \big[Z_r^{(u)}+(\sqrt2s-X_u(s))W_r^{(u)}\big],
\]
and $W_r^{(u)}\to0$, $Z_r^{(u)}\to Z_\infty^{(u)}$ almost surely. Thus, by conditional convergence followed by bounded convergence,
\begin{equation}\label{eq:cond-source}
 \law_{\PP_A}(\calE_t^{(1)})\Longrightarrow\rho_{\chi_A}.
\end{equation}
This argument needs only the usual unconditioned BBM extremal theorem, not an external stable convergence theorem.

Let $\pi_t^A=\law_{\PP_A}(\boldsymbol{\calE}_t)$. For every exponent $\psi\in I$ and the common $p$ of the exponent convention, Lemmas \ref{lem:source} and \ref{lem:moment} give
\begin{equation}\label{eq:cond-moment}
 \sup_t\E_A[S_\psi(\calE_t^{(i)})^p]\leq C_{\psi,p}/\PP(A),\qquad i=1,2.
\end{equation}
Consequently these laws are tight in $\X_\vartheta^2$; the limit in \eqref{eq:cond-source} has the requisite fractional source moments by lower semicontinuity. Since $A\in\mathscr F_s$, the transition identity \eqref{eq:asymptotic} also holds for $\pi_t^A$ when $t\geq s\vee1$. For any subsequential limit $\pi_*^A$ and each integer $L\geq1$, the argument of \eqref{eq:backward} gives a law $\mu_L^A$ with
\[
 \pi_*^A=\mu_L^A\sem_L,\qquad
 (\mu_L^A)_1=\rho_{\chi_A},\qquad
 \sup_L\int S_{\vartheta_\pm}(\mu_2)^p\,\mu_L^A(d\mu_1,d\mu_2)<\infty,
\]
where $\vartheta_-<\vartheta<\vartheta_+$ lie in $I$. In the proof of Lemma \ref{lem:moment} the homogeneous-frame estimate requires only the stationary source block moments and the initial terminal fractional moment. The source block bound follows by the same conditional many-to-one calculation for $\rho_{\chi_A}$. It follows that all evolutions from $\mu_L^A$ have uniformly tight terminal laws at deterministic times. Couple them to $\Pi_{\chi_A}$, whose terminal law is fixed and hence tight. The extended uniform attraction shows, for every bounded continuous local cylindrical $F$,
\[
 \pi_*^A F=\mu_L^A\sem_L F\longrightarrow\Pi_{\chi_A}F.
\]
Thus $\pi_t^A\Rightarrow\Pi_{\chi_A}$. In particular, for $F\in C_b(\X_\vartheta^2)$,
\begin{equation}\label{eq:stable-test}
 \lim_{t\to\infty}\E[\ind_A F(\boldsymbol{\calE}_t)]
 =\E[\ind_A\Pi_{Z_\infty}F].
\end{equation}
By linearity and bounded approximation the same identity holds for any bounded $\mathscr F_s$-measurable multiplier. For a bounded $\mathscr F_\infty$-measurable random variable $\Xi$, put $\Xi_s=\E[\Xi\mid\mathscr F_s]$. The error made by replacing $\Xi$ by $\Xi_s$ in the two sides of \eqref{eq:stable-test} is at most $2\|F\|_\infty\E|\Xi-\Xi_s|\to0$. This proves stable convergence relative to $\mathscr F_\infty$. The kernel $z\mapsto\Pi_z$ is measurable (indeed weakly continuous), by continuity of translations. The limit can therefore be realized by translating an independent sample from $\Pi_1$ by $\log Z_\infty/\sqrt2$. In particular, joint convergence with the positive variable $Z_\infty$ and continuity of translation give stable convergence of $\trans_{-\log Z_\infty/\sqrt2}\boldsymbol{\calE}_t$ to a sample of law $\Pi_1$ independent of $\mathscr F_\infty$.

\subsection{Convergence with immigration marks}\label{sec:marked-limit}
Put $E=\R\times[0,\infty)\times\R$ and write $\mathscr M_p(E)$ for its locally finite point measures with the vague topology. Denote by $\mathcal M_t$ the marked point measure in Theorem \ref{th:local}. Define $\mathfrak T_a$ on marked configurations by pushing forward $(x,r,\xi)\mapsto(x+a,r,\xi+a)$. We give the joint stationary construction and convergence, not just convergence of the marked marginal.

For $L>0$, run the homogeneous process from $\boldsymbol\mu\in\X_\vartheta^2$ to time $L$. Let $B_L$ be the marked measure of terminal descendants of immigrants born during $(0,L]$, with coordinates $(Y_v(L),L-s_v,Y_{\mathrm{imm}}(s_v))$. Initial terminal particles are retained in the dynamics but neither they nor their descendants are counted in $B_L$. Let $K_L(\boldsymbol\mu,\cdot)$ be the law of $(\boldsymbol\nu_L,B_L)$ on $\X_\vartheta^2\times\mathscr M_p(E)$.

\begin{technicallemma}[Continuity of the finite-window marked kernel]\label{lem:marked-kernel}
For each $L>0$, $K_L$ maps bounded continuous functions to bounded continuous functions.
\end{technicallemma}
\begin{proof}
For finite configurations converging with matched positions, the common-driver argument of Proposition \ref{prop:construct} gives, almost surely, identical acceptances for all sufficiently large indices. Every common newborn has the same parent and proposal index, so the founding immigration times coincide and the founding positions converge. Thus the joint output converges almost surely. For the infinite case truncate at a non-atom $-D$ of the two limiting input configurations. Common labels in the full and truncated systems have identical ancestry and marks, since a common proposal label has a common parent and all its ancestors are common. If $u_D$ is the removed total weight, \eqref{eq:finiteD} bounds the expected disagreement weight at time $L$ by $C_Lu_D$. For each $A>0$,
\[
 \PP\big(B_L|_{\{x\geq-A\}}\ne B_L^{[D]}|_{\{x\geq-A\}}\big)
 \leq C_Le^{\vartheta A}u_D.
\]
The unmarked weighted output distance is bounded by the same disagreement weight. These estimates imply convergence together in the product topology (use a countable compact exhaustion to metrize vague convergence). Along a convergent sequence of inputs, $u_D\to0$ uniformly by weak convergence of the weighted finite measures. First take the finite-configuration limit, then $D\to\infty$. This proves the claim.
\end{proof}

For $z>0$, let $\Upsilon_{z,L}=\Pi_z K_L$ be the joint law of the endpoint and its recent marked particles. It is covariant under simultaneous translation of the unmarked coordinates and $\mathfrak T_a$ of the marks. By stationarity and the Markov property, for integers $L'>L\geq1$, the image of $\Upsilon_{z,L'}$ under $(\boldsymbol\mu,B)\mapsto(\boldsymbol\mu,B|_{\{r<L\}})$ is $\Upsilon_{z,L}$. No immigrant is born at a fixed deterministic time, by the countable graphical clocks. For any finite collection of integer cutoffs the joint law is consequently specified by the largest cutoff and its restrictions. The spaces of point measures are standard Borel and restriction is measurable, so the countable Kolmogorov extension theorem supplies a common endpoint $(\mathcal S_z,\mathcal Q_z)\sim\Pi_z$ and nested marked measures $B_{z,L}$ with these laws. Each projects to a submeasure of $\mathcal Q_z$. Their increasing limit $\mathcal M_z$ is locally finite, since the number of atoms over a compact spatial interval is bounded by $\mathcal Q_z$ of that interval.

For $A>0$, if an atom of $\mathcal Q_z$ in $[-A,\infty)$ is absent from the spatial projection of $B_{z,L}$, a descendant of the terminal population at the start of the window reaches this half-line. By Lemma \ref{lem:family} and conditional Markov,
\begin{align*}
 \PP(\mathcal Q_z|_{[-A,\infty)}\ne(\operatorname{pr}_x B_{z,L})|_{[-A,\infty)})
 &\leq \E_{\Pi_z}[1\wedge (Ce^{\vartheta A-\lambda_\vartheta L}S_\vartheta(\nu_2))]\\
 &\leq C_{A,z}e^{-p\lambda_\vartheta L}.
\end{align*}
The last bound uses the stationary fractional moments of Proposition \ref{prop:existence} and translation. Borel--Cantelli, followed by a countable exhaustion in $A$, yields $\operatorname{pr}_x\mathcal M_z=\mathcal Q_z$ almost surely. Define $\mathcal M^\circ=\mathcal M_1$. By covariance of all the finite-window joint laws, the joint endpoint and marked limit at intensity $z$ is distributed as $(\trans_{\log z/\sqrt2}(\mathcal S^\circ,\mathcal Q_1),\mathfrak T_{\log z/\sqrt2}\mathcal M^\circ)$. This construction also specifies uniquely the joint law of the marks and the endpoint, without an assumption about ancestral labels on a two-sided infinite tree.

To pass from the original process to this stationary marked law, fix $L$ and take $t>L+1$. The Markov evolution over $[t-L,t]$, in the homogeneous frame started at $\boldsymbol{\calE}_{t-L}$, gives precisely $K_L$. The positions at elapsed time $u\in[0,L]$ in the original centered frame are obtained by adding
\[
 \delta_{t,L}(u)=\frac{3}{2\sqrt2}\log(1+u/(t-L)).
\]
Thus the endpoint shift is $\delta_{t,L}(L)$, and a mark $(x,r,\xi)$ is shifted to $(x+\delta_{t,L}(L),r,\xi+\delta_{t,L}(L-r))$. These shifts vanish uniformly for fixed $L$. Their effect on the joint law tends to zero: translations are jointly continuous on the weighted state space, and for compactly supported continuous marked tests the change is bounded by their modulus of continuity on a slightly enlarged compact times the number of atoms there. The latter is tight by the terminal weight bound (or by the tight joint output of $K_L$). More explicitly, under $\PP_A$ for any $A\in\mathscr F_s$, $\PP(A)>0$, and $t-L\geq s$, the unshifted output law is $\pi_{t-L}^A K_L\Rightarrow\Pi_{\chi_A}K_L$ by Lemma \ref{lem:marked-kernel}. The vanishing shifts preserve this weak limit. It follows that
\[
 \law_{\PP_A}(\boldsymbol{\calE}_t,\mathcal M_t|_{\{r<L\}})
 \Longrightarrow\int\Upsilon_{z,L}\chi_A(dz).
\]
For any nonnegative $\varphi\in C_c(E)$ choose $L$ larger than the upper endpoint of its age support. Then $\langle\varphi,\mathcal M_t\rangle$ is unchanged by this restriction, as is the corresponding integral for $\mathcal M_z$. Testing against products $F(\boldsymbol\mu)e^{-\langle\varphi,M\rangle}$, $F\in C_b(\X_\vartheta^2)$, identifies the joint limit; these tests determine probability laws on the product space. Tightness of the marked coordinate follows from Theorem \ref{th:local}, also under $\PP_A$ by division by $\PP(A)$, and the unmarked coordinate is tight by \eqref{eq:cond-moment}. Hence the conditional joint convergence holds for all bounded continuous tests. Repeating the $\Xi_s$ approximation after \eqref{eq:stable-test} gives the claimed stable joint convergence. In particular the normalized marked sample and its unmarked endpoint can be taken jointly independent of $\mathscr F_\infty$ on an extension of the original probability space.

\section{Right tails and a single-cluster expansion}\label{sec:tails}
Throughout this section, the assumptions of Theorem \ref{th:main} hold. Work in the homogeneous critical frame with the normalized source law $\rho_1$, and write $W=\max\mathcal Q_{\alpha,f,R}$. Denote by $M_T$ the type 2 maximum at time $T$ when the source starts from $\rho_1$ and the type 2 configuration is empty. All maxima of empty configurations are $-\infty$. Constants below may depend on the fixed model parameters and the chosen exponent, but not on $T$ or on the level of the maximum.

\begin{theorem}[Right-tail bounds]\label{th:tails}
There are constants $0<c<C<\infty$ such that
\begin{equation}\label{eq:tail-W}
c e^{-\sqrt2 x}\leq\PP(W>x)\leq C e^{-\sqrt2 x},\qquad x\geq0.
\end{equation}
The same bounds hold for $M_T$ uniformly over $T\geq1$. For the limiting centered maximum of the original system, denoted by $M_\infty^{(2)}$, one has
\begin{equation}\label{eq:tail-mixed}
\PP(M_\infty^{(2)}>x)\asymp x e^{-\sqrt2 x},\qquad x\to\infty,
\end{equation}
where $\asymp$ denotes two-sided bounds by strictly positive finite constants.
\end{theorem}

\begin{lemma}[Critical weak moment of the source]\label{lem:stable}
Fix $\vartheta\in I$ and put $\sigma=\sqrt2/\vartheta\in(0,1)$. For a decoration $\mathcal D$ of the classical source let $A=S_\vartheta(\mathcal D)$. Then $\E A^\sigma<\infty$, and for $\nu\sim\rho_1$,
\begin{equation}\label{eq:stable}
\E e^{-uS_\vartheta(\nu)}=\exp(-K u^\sigma),\qquad
K=\frac{c_*}{\sqrt2}\Gamma(1-\sigma)\E A^\sigma,\quad u>0.
\end{equation}
In particular $\PP(S_\vartheta(\nu)>y)\leq C y^{-\sigma}$ for every $y>0$.
\end{lemma}
\begin{proof}
Write the source as $\sum_i\trans_{p_i}\mathcal D_i$. The marked centers have intensity measure given by the product of $c_*e^{-\sqrt2 p}dp$ and $\law(\mathcal D)$. Lemma \ref{lem:source} gives $S_\vartheta(\nu)<\infty$ almost surely. By the Poisson Laplace functional and the change of variables $r=e^{\vartheta p}$,
\begin{align*}
-\log\E e^{-u S_\vartheta(\nu)}
&=\frac{c_*}{\vartheta}\int_0^\infty r^{-1-\sigma}\E[1-e^{-urA}]\,dr\\
&=\frac{c_*\Gamma(1-\sigma)}{\sqrt2}u^\sigma\E A^\sigma.
\end{align*}
Tonelli's theorem justifies the equality even before finiteness of $\E A^\sigma$ has been shown. The left side is finite because the Laplace transform is strictly positive. This proves \eqref{eq:stable}; the tail bound follows from
$\PP(S_\vartheta(\nu)>y)\leq (1-\E e^{-S_\vartheta(\nu)/y})/(1-e^{-1})$.
\end{proof}

\begin{lemma}[Exponential convolution]\label{lem:convweak}
Let $(\nu_s^{(1)})_{s\in\R}$ be a two-sided stationary normalized source, whose existence follows from invariance and consistent finite-dimensional distributions. For every $b>0$,
\begin{equation}\label{eq:convweak}
\PP\left(\int_L^\infty e^{-br}S_\vartheta(\nu_{-r}^{(1)})\,dr>y\right)
\leq C_b e^{-\sigma bL} y^{-\sigma},\qquad L\geq0,\ y>0.
\end{equation}
\end{lemma}
\begin{proof}
For any unit block $[s,s+1]$, its weight integral $J$ satisfies $\E[J\mid\nu_s^{(1)}]\leq C S_\vartheta(\nu_s^{(1)})$ by many-to-one. The elementary identity
\begin{equation}\label{eq:truncweak}
\E\min(1,X/y)=y^{-1}\int_0^y\PP(X>u)\,du\leq C' y^{-\sigma}
\end{equation}
holds for any nonnegative $X$ with $\PP(X>u)\leq C u^{-\sigma}$, since $\sigma<1$. By conditional Markov, Lemma \ref{lem:stable} and \eqref{eq:truncweak},
\[
\PP(J>y)\leq\E\min(1,CS_\vartheta(\nu_s^{(1)})/y)\leq C' y^{-\sigma}.
\]
Set $J_n=\int_{L+n}^{L+n+1}S_\vartheta(\nu_{-r}^{(1)})\,dr$ and $b_n=(1-e^{-b/2})e^{-bn/2}$. Then $\sum_n b_n=1$, and stationarity gives the same tail bound for every $J_n$. Therefore
\begin{align*}
\PP\left(\int_L^\infty e^{-br}S_\vartheta(\nu_{-r}^{(1)})\,dr>y\right)
&\leq\sum_{n\geq0}\PP(J_n>y b_n e^{b(L+n)})\\
&\leq C y^{-\sigma}e^{-\sigma bL}\sum_{n\geq0}e^{-\sigma bn/2}.
\end{align*}
This proves \eqref{eq:convweak} without time independence.
\end{proof}

\begin{proof}[Proof of Theorem \ref{th:tails}]
Use $\lambda=\lambda_\vartheta>0$ from \eqref{eq:lambda}. The family estimate gives, for the empty-initial system, conditional on the source over $[-T,0]$,
\[
\E[S_\vartheta(\nu_0^{(2)})\mid\text{source}]
\leq C\alpha\int_0^T e^{-\lambda r}S_\vartheta(\nu_{-r}^{(1)})\,dr.
\]
Conditional Markov in truncated form, Lemma \ref{lem:convweak}, and \eqref{eq:truncweak} yield $\PP(S_\vartheta(\nu_0^{(2)})>y)\leq C y^{-\sigma}$ uniformly over $T\geq0$. In the stationary joint system the same conditional estimate, now also conditioning on the initial terminal configuration at $-T$, includes the extra term $Ce^{-\lambda T}S_\vartheta(\nu_{-T}^{(2)})$. By stationarity and finiteness of this weight, that term converges to zero in probability as $T\to\infty$. For nonnegative $u,v$, $\min(1,u+v)\leq\min(1,u)+\min(1,v)$. Consequently the extra term makes a vanishing contribution to the conditional Markov bound for each fixed $y>0$, and we obtain
\begin{equation}\label{eq:type2weak}
\PP(S_\vartheta(\mathcal Q_{\alpha,f,R})>y)\leq C y^{-\sigma},\qquad y>0.
\end{equation}
One may use a two-sided stationary joint realization or simply apply this argument at a terminal time $T$ starting with the invariant law. All source convolution estimates concern only its stationary marginal. Since a particle above $x$ has weight exceeding $e^{\vartheta x}$, these bounds prove the upper estimates with $\sigma\vartheta=\sqrt2$.

For the lower bound follow the persistent line of the rightmost source particle at time $-1$ and its first immigrant during $[-1,0]$. Conditional on the initial configuration and the immigration time, the total displacement is Gaussian of mean $-\sqrt2$ and variance one. The probability of immigration and positive displacement is $q=(1-e^{-\alpha})\PP(N(-\sqrt2,1)>0)>0$, independent of the starting position. That immigrant remains present at time zero. Hence the probability of a terminal particle above $x$ is at least
\[
q\PP(\max\nu_{-1}^{(1)}>x)
=q\big[1-\exp(-c_* e^{-\sqrt2 x}/\sqrt2)\big].
\]
This is bounded below by $c e^{-\sqrt2 x}$ for $x\geq0$. The argument uses only the last unit interval, so it also applies to every empty-initial evolution of duration $T\geq1$.

For the mixed law, Theorem \ref{th:main} gives $e^{\sqrt2 M_\infty^{(2)}}\overset d= Z_\infty U$ with $U=e^{\sqrt2 W}$ independent of $Z_\infty$. By \eqref{eq:tail-W}, $\PP(U>y)\asymp y^{-1}$ for $y\geq1$. The derivative martingale tail satisfies $\PP(Z_\infty>z)\sim c_Z/z$ for a positive constant in our normalization (see \cite[Eq. (1.8)]{MaillardPain}, which uses a rescaled normalization). Thus, for $y\geq2$, conditioning on $U$ bounds $\PP(Z_\infty U>y)$ above by $C y^{-1}\E[U;U\leq y]+\PP(U>y)$. It is bounded below by $c y^{-1}\E[U;1\leq U\leq y/z_0]$ with a fixed sufficiently large $z_0$. The tail integration identity $\E[U;U\leq r]=\int_0^r\PP(U>u)du-r\PP(U>r)$ shows that both truncated expectations grow on the order of $\log y$. Substituting $y=e^{\sqrt2 x}$ proves \eqref{eq:tail-mixed}.
\end{proof}

\begin{proposition}[Age localization conditional on an extreme event]\label{prop:rareloc}
In the stationary normalized joint process, let $E_{L,x}$ be the event that at time zero a particle above $x$ descends, by type 2 births alone, from a particle already present at time $-L$. There are $C,b>0$ such that
\[
\PP(E_{L,x}\mid W>x)\leq Ce^{-bL},\qquad L,x\geq0.
\]
\end{proposition}
\begin{proof}
The family contraction and conditional Markov give
\[
\PP(E_{L,x})\leq\E\min(1,Ce^{-\lambda L-\vartheta x}S_\vartheta(\nu_{-L}^{(2)})).
\]
By \eqref{eq:type2weak} and \eqref{eq:truncweak}, this is at most $C'e^{-\sigma\lambda L-\sqrt2 x}$. Divide by the lower bound of \eqref{eq:tail-W}.
\end{proof}

\subsection{The single-cluster expansion on a fixed time interval}
For $\epsilon>0$, use the stationary source law $\rho_\epsilon=\trans_{\log\epsilon/\sqrt2}\rho_1$ with center intensity $\epsilon c_*e^{-\sqrt2 y}dy$. Start the terminal population empty and write $p_T(\epsilon)$ for the probability of at least one type 2 particle above zero after time $T$. Let $V_T$ be the type 2 maximum at time $T$ from a single source decoration $\mathcal D$ at zero and empty type 2, using the same two-type evolution. In particular $e^{\sqrt2 V_T}=0$ if the terminal population is empty.

\begin{proposition}[Fixed-window single-cluster principle]\label{prop:single}
For each $T>0$,
\begin{equation}\label{eq:single}
\lim_{\epsilon\downarrow0}\frac{p_T(\epsilon)}{\epsilon}
=C_T:=\frac{c_*}{\sqrt2}\E[e^{\sqrt2 V_T}].
\end{equation}
Moreover $0<c\leq C_T\leq C<\infty$ uniformly over $T\geq1$.
\end{proposition}
\begin{proof}
For an initial marked center $(p_i,\mathcal D_i)$ put $w_i=e^{\vartheta p_i}S_\vartheta(\mathcal D_i)$. By Poisson mapping and Lemma \ref{lem:stable}, the intensity measure of the $w_i$ has tail $\epsilon K_0 u^{-\sigma}$ at $u>0$, where $K_0=(c_*/\sqrt2)\E A^\sigma$. For a fixed $\delta>0$ the number $N_\delta$ of weights greater than $\delta$ is Poisson with mean $\epsilon K_0\delta^{-\sigma}$, independent of the configuration of smaller weights. For $S_\delta=\sum_{w_i\leq\delta}w_i$, Campbell's formula yields
\[
\E S_\delta=\int_0^\delta u\,\epsilon K_0 \sigma u^{-\sigma-1}\,du
=\frac{\epsilon\, \sigma\, K_0}{1-\sigma}\,\delta^{1-\sigma}.
\]

If $N_\delta=0$, reference cascade domination implies that the probability of a terminal particle above zero is at most $C_T'\E S_\delta$. If $N_\delta\geq2$ the contribution is $O_\delta(\epsilon^2)$. When $N_\delta=1$, compare with the system containing only the unique large source cluster. Lemma \ref{lem:disagree} gives, conditionally on the full initial marked configuration, a probability of a label disagreement above zero at time $T$ at most $C_T' S_\delta$. Writing $E_{\rm diff}$ for the disagreement event above zero, independence of $S_\delta$ and $N_\delta$ gives
\[
\PP(E_{\rm diff},N_\delta=1)
\leq C_T'\PP(N_\delta=1)\E S_\delta
=O_{T,\delta}(\epsilon^2).
\] This comparison does not require an inclusion order of interacting populations.

For $q_T(p,\mathcal D)=\PP(p+V_T>0\mid\mathcal D)$, the Poisson formula for exactly one large cluster gives its contribution as
\[
\epsilon e^{-\epsilon K_0\delta^{-\sigma}}c_*\int_{\R} e^{-\sqrt2 p}
\E[q_T(p,\mathcal D)\ind_{\{e^{\vartheta p}A>\delta\}}]dp.
\]
The error estimates above bound the difference of this expression and $p_T(\epsilon)$ by $O_T(\epsilon\delta^{1-\sigma})+O_{T,\delta}(\epsilon^2)$. The unrestricted integrand is integrable: reference cascade domination gives $q_T(p,\mathcal D)\leq\min(1,C_T'e^{\vartheta p}A)$, whose intensity integral is finite by $\sigma<1$ and $\E A^\sigma<\infty$. Divide by $\epsilon$, let $\epsilon\downarrow0$, then $\delta\downarrow0$. Tonelli and translation covariance give
\[
c_*\int_{\R}e^{-\sqrt2 p}\PP(p+V_T>0)dp
=\frac{c_*}{\sqrt2}\E[e^{\sqrt2 V_T}].
\]
Finally $p_T(\epsilon)=\PP(M_T>-(\log\epsilon)/\sqrt2)$. For $T\geq1$ and $0<\epsilon\leq1$, Theorem \ref{th:tails} gives $c\epsilon\leq p_T(\epsilon)\leq C\epsilon$, proving the last assertion.
\end{proof}

\begin{remark}[Persistent immigrants alone]\label{rem:imm-tail}
Consider the stationary population consisting only of the original immigrant roots, with no internal births, and denote its maximum by $W^{\rm imm}$. Its conditional Poisson intensity is described in Section \ref{sec:existence}. Let $C_T^{\rm imm}$ be the constant in \eqref{eq:single} for the auxiliary dynamics with type 2 birth rate identically zero. The same proof applies to this dynamics: the finite-time comparison follows directly from independence of immigrant trajectories, and the moment estimates use the Brownian decay $b=\sqrt2\vartheta-\vartheta^2/2>0$ in place of $\lambda$. Thus $C_T^{\rm imm}$ is positive for $T>0$ and uniformly bounded for $T\geq1$. In a stationary source realization, extending the immigration window adds persistent roots, so $C_T^{\rm imm}$ is nondecreasing. By Lemma \ref{lem:convweak} and conditional Markov, the probability of a root older than $T$ above $x\geq0$ is at most $Ce^{-\sigma bT-\sqrt2x}$. Equivalently, for the source of intensity $\epsilon\leq1$ the probability of such a root above zero is at most $C\epsilon e^{-\sigma bT}$. Hence the two limits can be interchanged in this auxiliary model, giving
\[
\PP(W^{\rm imm}>x)\sim C_\infty^{\rm imm}e^{-\sqrt2x},\qquad
C_\infty^{\rm imm}=\lim_{T\to\infty} C_T^{\rm imm}\in(0,\infty).
\]
The original immigrant roots are present in any stationary interacting realization over each finite past window, so this gives $\liminf_{x\to\infty}e^{\sqrt2 x}\PP(W>x)\geq C_\infty^{\rm imm}$. In the full interacting model, however, \eqref{eq:single} does not prove a stationary tail equivalent: old particles may influence recent births even if their own descendants do not reach the extremal window.
\end{remark}

\section{Failure of the decorated Poisson structure}\label{sec:nonpoisson}
An exponentially decorated Poisson point process with deterministic center intensity $ce^{-\sqrt2x}dx$ is exponentially stable under independent superposition: shifting by $\log n/\sqrt2$ gives the law of the sum of $n$ independent copies. See \cite{MaillardStable,SZ} for the general point-process context, and \cite{MMconv} for the related branching-convolution characterization under branching hypotheses. Only the necessary superposition property is used here. We prove Theorem \ref{th:nonpoisson} using a noninteracting population contained in the terminal population. Fix any $\vartheta\in I$; by the exponent convention in Section \ref{sec:family},
\begin{equation}\label{eq:tilt-gap}
 \lambda_\vartheta>\vartheta^2/2-1.
\end{equation}
No further restriction on $I$ is needed. Put $b=f_\infty\in[0,1)$, $\sigma=\sqrt2/\vartheta\in(0,1)$ and $d_\vartheta=\vartheta^2/2-\sqrt2\vartheta$.

\subsection{A stationary colored system and its autonomous reference}
Color terminal particles either $B$ (baseline) or $C$ (additional). Immigrants from the source have color $B$. Each proposal of a $B$ particle with uniform mark $u\leq b$ is accepted and produces a $B$ child; a proposal with $b<u\leq f(n)$ produces a $C$ child; other proposals are rejected. All accepted children of $C$ particles have color $C$. Parents retain their colors, and $n$ counts all terminal neighbors, regardless of color. Thus forgetting colors gives exactly the original interacting system. The pair consisting of the source and $B$ is autonomous: $B$ reproduces at constant rate $b$ and receives the source immigrants.

\begin{figure}[tbp]
\centering
\begin{tikzpicture}[font=\small,x=1cm,y=1cm]
  \draw[bbmsource!75,densely dashed,rounded corners=3pt,line width=.7pt] (-.25,.95) rectangle (6.75,4.65);
  \node[anchor=south,text=bbmsource,font=\footnotesize] at (3.25,4.71) {Autonomous source--$B$ subsystem};
  \node[draw=bbmsource,fill=bbmsource!7,rounded corners=2pt,minimum width=2.35cm,minimum height=1.18cm,align=center] (A) at (1.3,1.65) {Type 1\\Source $\nu_1$};
  \node[draw=bbmshared,fill=bbmshared!8,rounded corners=2pt,minimum width=2.35cm,minimum height=1.18cm,align=center] (B) at (5.0,1.65) {Color $B$\\Baseline $\nu_B$};
  \node[draw=bbmextra,fill=bbmextra!7,rounded corners=2pt,minimum width=2.35cm,minimum height=1.18cm,align=center] (C) at (8.95,1.65) {Color $C$\\Additional $\nu_C$};
  \draw[bbmflow,bbmsource] (A.east)--(B.west) node[midway,above] {$\alpha$};
  \draw[bbmflow,bbmextra] (B.east)--(C.west) node[midway,above,fill=white,inner sep=1pt] {$f(n)-b$};
  \draw[bbmflow,bbmsource] (A.north west) to[out=125,in=55,looseness=2.65] node[above] {$1$} (A.north east);
  \draw[bbmflow,bbmshared] (B.north west) to[out=125,in=55,looseness=2.65] node[above] {$b$} (B.north east);
  \draw[bbmflow,bbmextra] (C.north west) to[out=125,in=55,looseness=2.65] node[above] {$f(n)$} (C.north east);
  \draw[black!65,line width=.7pt] (3.825,.87)--(3.825,.64)--(10.125,.64)--(10.125,.87);
  \node[align=center] at (6.975,.27) {Terminal population $\nu_2=\nu_B+\nu_C$};
  \node[align=center,font=\footnotesize] at (6.975,-.13) {$n$ counts neighbors of both colors.};
\end{tikzpicture}
\caption{Color decomposition used in the proof of Theorem~\ref{th:nonpoisson}. Here $b=f_\infty$; arrows give rates per parent of producing one additional particle, while every parent persists. The constant-rate source--$B$ subsystem (dashed enclosure) can be constructed independently of the additional reproduction clocks. All other terminal births are density-dependent, with $n$ denoting the parent's neighbor count across both colors. AI-assisted LaTeX/TikZ schematic.}
\label{fig:color}
\end{figure}
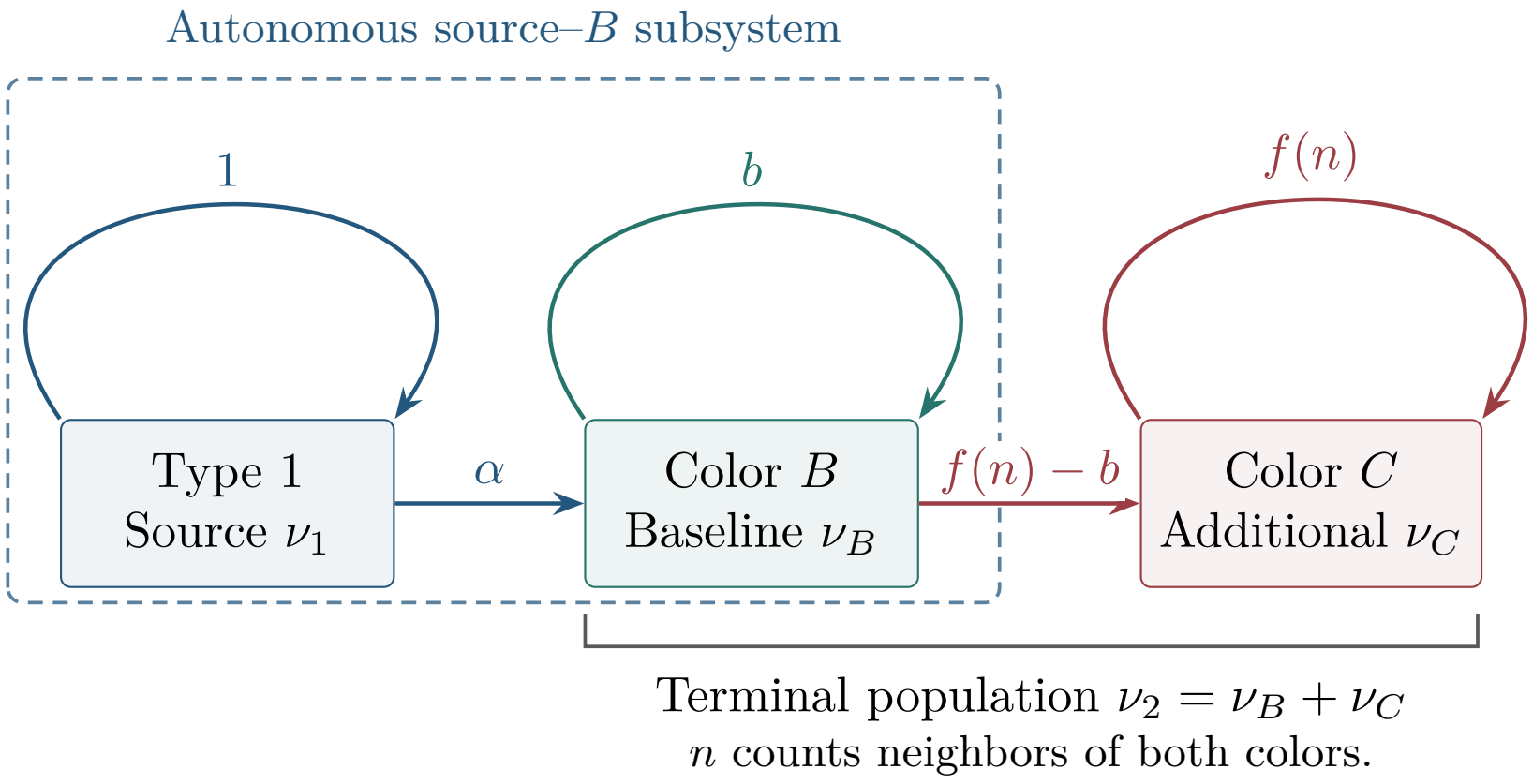

The birth rates of the colored system are summarized in Figure~\ref{fig:color}.

\begin{lemma}[Stationary coloring and reference superposition]\label{lem:color}
For each $z>0$ the colored system admits an invariant law $\Gamma_z$ on $\X_\vartheta^3$ whose uncolored projection is $\Pi_z$. The joint source--$B$ marginal, denoted by $\Gamma_z^B$, is unique among invariant laws of the autonomous pair with source marginal $\rho_z$. Its stationary path law on any bounded time interval is covariant by translation and additive under independent superposition in the parameter $z$. In particular, with $W(t)=S_\vartheta(\nu_B(t))$, there is $K_B\in(0,\infty)$ such that
\begin{equation}\label{eq:base-laplace}
 \E_{\Gamma_z}e^{-uW(0)}=\exp(-zK_Bu^\sigma),\qquad u\geq0.
\end{equation}
\end{lemma}
\begin{proof}
The colored system has the construction and Feller property of Proposition \ref{prop:construct}. To see this, match initial labels only when their types and colors agree and use the same uniform marks for matched proposals. An accepted common child has the same color in both systems. For common terminal parents the discrepancy intensity is still \eqref{eq:diff}, since neighbor counts ignore colors; the two-group attribution bound is unchanged. The reference reservoir and finite-time disagreement bound therefore extend to the three coordinates, with the sum of the two terminal disagreement weights in place of $D_2$. In the finite-system continuity argument, common acceptances and common marks imply common colors as well as common labels. Taking left truncations as in Proposition \ref{prop:construct} proves the assertion. This argument also permits using separate proposal clocks for marks in $[0,b]$ and $(b,1]$: their union is the original marked Poisson measure.

Start the colored system with $(\nu_1,\nu_C)\sim\Pi_z$ and $\nu_B=0$. Its projected law is $\Pi_z$ at all times. For each exponent $\psi\in I$,
\[
 S_\psi(\nu_B(t))+S_\psi(\nu_C(t))=S_\psi(\nu_2(t)).
\]
The stationary fractional moments of $\Pi_z$ and the compactness argument of Proposition \ref{prop:existence} imply tightness of the colored time averages in $\X_\vartheta^3$. Their weak subsequential limits are invariant by the Feller property, and project to $\Pi_z$ by continuity of addition. This constructs $\Gamma_z$; uniqueness of the full colored law is not required below.

For the autonomous pair, the expected weight at time $t$ of descendants of its initial $B$ particles, conditional on the initial state, equals
\[
 e^{-\beta_\vartheta t}S_\vartheta(\nu_B(0)),\qquad
 \beta_\vartheta=1-b-(\vartheta-\sqrt2)^2/2>0.
\]
This follows from the many-to-one identity and Tonelli, and $\beta_\vartheta>0$ by the choice of $I$. If two invariant laws of the autonomous pair share the source marginal $\rho_z$, couple their initial sources identically and then use the same future source, immigrants and immigrant descendants. Their only disagreements are descendants of the two initial $B$ populations. For each $\delta>0$ the probability that their total disagreement weight exceeds $\delta$ is bounded by
\[
 \E\left[1\wedge\frac{e^{-\beta_\vartheta t}}{\delta}
 (S_\vartheta(\nu_B(0))+S_\vartheta(\widetilde\nu_B(0)))\right]\longrightarrow0.
\]
No first moment of the initial weights is needed. The bounded-Lipschitz distance between the stationary weighted state laws is zero in the limit, giving uniqueness. Since the autonomous dynamics are linear and $\rho_{z_1}*\rho_{z_2}=\rho_{z_1+z_2}$ by the Poisson formula, the independent superposition of stationary pairs has the same law as the stationary pair at $z_1+z_2$. The same identity for path laws follows from the autonomous dynamics started in these laws. Translation covariance and uniqueness give $\Gamma_z^B=\trans_{\log z/\sqrt2}\Gamma_1^B$.

The population $B$ is nonempty almost surely in stationarity: from a nonempty source, a persistent source particle emits an immigrant by time $t$ with probability $1-e^{-\alpha t}$, and that immigrant remains in $B$. Thus $0<W(0)<\infty$ almost surely. For fixed $u>0$ the negative logarithm of its Laplace transform is additive in $z$ and continuous by the shift relation. It equals $z$ times its value at $1$. Since $W$ at intensity $z$ has law $z^{1/\sigma}W$ at intensity $1$, taking $z=u^\sigma$ in the relation at argument one gives \eqref{eq:base-laplace} with $K_B=-\log\E_{\Gamma_1}e^{-W(0)}\in(0,\infty)$.
\end{proof}

\subsection{An estimate under terminal exponential tilting}
Write $V(t)=S_\vartheta(\nu_C(t))$ and define the weighted upper bound on the rates of births from $B$ into $C$ by
\[
\begin{aligned}
 \mathcal R_B(t)&=\sum_{v\in\nu_B(t)}e^{\vartheta Y_v(t)}(f(N_B(v,t))-b),\\
 N_B(v,t)&=\nu_B(t)([Y_v(t)-R,Y_v(t)+R])-1.
\end{aligned}
\]
In compensators the neighbor counts are evaluated before the proposal. This distinction does not affect time integrals. Since $n_t(v)\geq N_B(v,t)$, the actual weighted rate is bounded by $\mathcal R_B(t)$, and $0\leq \mathcal R_B(t)\leq W(t)$. For $r\geq0$ put
\[
 h_z(r)=e^{zK_B}\E_{\Gamma_z}[e^{-W(r)}\mathcal R_B(0)].
\]
This depends only on the autonomous reference path law, not on the choice of $\Gamma_z$. Stationarity gives the equivalent expression with $W(T)$ and $\mathcal R_B(T-r)$ for any $T\geq r$.

\begin{lemma}[Tilted reference moments]\label{lem:tilted-reference}
For some $C_\vartheta<\infty$, for every integer $n\geq1$ and $r\geq0$,
\begin{equation}\label{eq:tilted-ref-bound}
 \frac{h_n(r)}n\leq C_\vartheta e^{(\vartheta^2/2-1)r},\qquad
 \lim_{n\to\infty}\frac{h_n(r)}n=0\quad\text{for each fixed }r.
\end{equation}
\end{lemma}
\begin{proof}
At intensity one, conditional on the initial state, the persistent trajectories of all initially present $B$ particles give $W(r)\geq\sum_i w_iM_i$, where $w_i=e^{\vartheta Y_i(0)}$, $W(0)=\sum_i w_i$, and the $M_i$ have the law of $M=\exp(\vartheta B_r-\sqrt2\vartheta r)$. By convexity of the exponential and conditional expectation (the infinite sum is justified by nonnegativity),
\[
 \E[W(0)e^{-W(r)}\mid\mathscr F_0]
 \leq \E\left[\sum_i w_i e^{-W(0)M_i}\mid\mathscr F_0\right]
 =W(0)\E_M[e^{-W(0)M}].
\]
By differentiating \eqref{eq:base-laplace} at positive arguments,
\begin{align*}
 \E_{\Gamma_1}[W(0)e^{-W(r)}]
 &\leq \E_M[\sigma K_B M^{\sigma-1}e^{-K_BM^\sigma}]\\
 &\leq \sigma K_B\exp\left(r\left[\tfrac12\vartheta^2(\sigma-1)^2-\sqrt2\vartheta(\sigma-1)\right]\right)\\
 &=\sigma K_B e^{(\vartheta^2/2-1)r}.
\end{align*}
Differentiation at $u>0$ uses boundedness of $w e^{-uw}$, not a finite mean. Consequently under the tilted path law on $[0,r]$ with density $e^{K_B-W(r)}$, the expected initial weight is at most $C_\vartheta e^{(\vartheta^2/2-1)r}$.

By Lemma \ref{lem:color}, under intensity $n$ the reference path is a superposition of $n$ independent intensity-one paths. The tilt factorizes since $W_n(r)=\sum_{j=1}^n W^{(j)}(r)$. Under the tilted path law the components are therefore independent with the tilted intensity-one law. Using symmetry,
\begin{equation}\label{eq:tilted-sym}
 \frac{h_n(r)}n=\widehat{\E}\left[\sum_{v\in\nu_B^{(1)}(0)}e^{\vartheta Y_v(0)}
 (f(N_n(v))-b)\right],
\end{equation}
where $N_n(v)$ is the number of $B$ neighbors of this particle in the superposition (excluding itself). In the intensity-one stationary reference, every nonempty open interval has positive probability of containing a $B$ particle. Indeed, a selected initial $B$ particle has a positive Brownian transition probability to that interval at time one, and invariance applies. The same positive probability holds under the tilt, whose density is strictly positive. Conditional on the first component, the independent remaining components therefore supply infinitely many neighbors in $[Y_v(0)-R,Y_v(0)+R]$ almost surely as $n\to\infty$, simultaneously for its countably many particles. Couple the tilted components as an infinite independent sequence to make this statement precise. Thus $f(N_n(v))-b\to0$. The sum in \eqref{eq:tilted-sym} is dominated by the first component's weight, integrable by the preceding estimate. Dominated convergence proves both assertions.
\end{proof}

\begin{lemma}[Tilted contraction of additional families]\label{lem:tilted-extra}
With the above notation,
\begin{equation}\label{eq:tilted-extra}
 e^{zK_B}\E_{\Gamma_z}[e^{-W(0)}V(0)]
 \leq C\int_0^\infty e^{-\lambda_\vartheta r}h_z(r)\,dr,
\end{equation}
where $C$ is independent of $z$. The inequality is valid in $[0,\infty]$.
\end{lemma}
\begin{proof}
Fix $T<\infty$. Decompose $V(T)=V^{\rm old}(T)+V^{\rm new}(T)$ into descendants of initial $C$ particles and descendants of $B$-to-$C$ births after time zero. These are disjoint families: once a line enters color $C$, all its descendants have that color.

\emph{Conditioning.} Use two independent marked Poisson measures for $B$ parents, with mark domains $[0,b]$ and $(b,1]$ and Lebesgue mark intensity. Assign children different label namespaces according to these two proposal kinds. Conditional on the initial colored state, the whole autonomous source--$B$ reference up to $T$ uses only source drivers, $B$ Brownian drivers and the low-mark $B$ clocks. In particular it uses no high-mark $B$ clocks and no drivers of $C$ labels. More formally, after the initial state is fixed, the potential source labels and their potential immigrant roots can be indexed before thinning. The possible $B$ descendants of these roots and of the initial $B$ roots use only low-mark proposal indices, while a $C$ root issued from $B$ uses a high-mark index and every descendant of that root uses the $C$ namespace. These are disjoint countable subcollections of the independent reference drivers. We may reveal the source and all the Brownian and low-mark drivers of the potential $B$ labels on $[0,T]$. Denote the resulting external sigma field, including the initial state, by $\mathscr G_T^B$. The high-mark $B$ measures and all $C$ drivers retain their product law conditionally on $\mathscr G_T^B$. In particular $W(T)$ is $\mathscr G_T^B$-measurable, and the original interacting process is adapted in the filtration initially enlarged by this sigma field. Predictable integrands for its high-mark proposals still have the original compensators. All claims are understood under the regular conditional laws for almost every realization of the external data.

The contraction proof of Lemma \ref{lem:family} applies to a $C$ family under this enlargement: it uses only the drivers of the family, and its forced rejection event is valid whatever the other particles do. It applies also at a stopping time $\tau\leq T$ of birth of a new $C$ root, with the remaining length $T-\tau$ known at $\tau$. The root's drivers have not been used before activation, and the unused increments of the countable independent Brownian and Poisson drivers satisfy the strong Markov property in the enlarged filtration. This last assertion follows by conditioning on the revealed subcollection and applying independent increments at finite-valued approximations of bounded stopping times; it can equivalently be implemented by assigning fresh independent drivers at each activation. The unit-block proof of the contraction is uniform in the initial environment and the last fractional interval. Hence, if the root is born at $y$, its terminal descendant weight $U_{\tau,T}$ satisfies
\[
 \E[U_{\tau,T}\mid\mathscr F_\tau\vee\mathscr G_T^B]
 \leq Ce^{\vartheta y}e^{-\lambda_\vartheta(T-\tau)}.
\]
Use this bound for the countable potential high-mark proposals, multiplying by their acceptance indicators and by the revealed factor $e^{-W(T)}$. Tonelli and the compensation formula under the enlarged filtration then give
\begin{align*}
 \E[e^{-W(T)}V^{\rm new}(T)]
 &\leq C\E\left[e^{-W(T)}\int_0^T e^{-\lambda_\vartheta(T-s)}
 \sum_{v\in\nu_B(s-)} e^{\vartheta Y_v(s)}(f(n_{s-}(v))-b)\,ds\right]\\
 &\leq C\int_0^T e^{-\lambda_\vartheta(T-s)}\E[e^{-W(T)}\mathcal R_B(s)]\,ds.
\end{align*}
All weighted birth sums and integrated rates are locally finite almost surely by the reservoir bound; nonnegative integrands allow compensation and Tonelli without assuming integrability of the un-tilted stationary weights. By stationarity and \eqref{eq:base-laplace}, for the tilted measure with density $e^{zK_B-W(T)}$ (denoted by $\widehat{\PP}_{z,T}$) this reads
\begin{equation}\label{eq:new-tilt}
 \widehat{\E}_{z,T}V^{\rm new}(T)\leq C\int_0^T e^{-\lambda_\vartheta r}h_z(r)\,dr.
\end{equation}

\emph{Removal of initial families.} In the natural, unenlarged filtration Lemma \ref{lem:family} gives $\E[V^{\rm old}(T)\mid\mathscr F_0]\leq Ce^{-\lambda_\vartheta T}V(0)$. Since $V(0)<\infty$ almost surely, conditional Markov with the bound capped by one gives $V^{\rm old}(T)\to0$ in probability. For fixed $z$ the tilt density is at most $e^{zK_B}$, so for each fixed $M<\infty$,
\[
 \widehat{\E}_{z,T}[V^{\rm old}(T)\wedge M]\longrightarrow0.
\]
By stationarity of the colored law, and $V(T)=V^{\rm old}(T)+V^{\rm new}(T)$,
\begin{align*}
 e^{zK_B}\E[e^{-W(0)}(V(0)\wedge M)]
 &=\widehat{\E}_{z,T}[V(T)\wedge M]\\
 &\leq C\int_0^T e^{-\lambda_\vartheta r}h_z(r)\,dr
      +\widehat{\E}_{z,T}[V^{\rm old}(T)\wedge M].
\end{align*}
First let $T\to\infty$ for fixed $z,M$, then $M\to\infty$ by monotone convergence. This proves \eqref{eq:tilted-extra}. In particular we have not assumed the finiteness of the tilted mean of $V$ in order to eliminate the initial families, nor used a two-sided colored genealogy.
\end{proof}

\subsection{Contradiction with superposition}
\begin{proof}[Proof of Theorem \ref{th:nonpoisson}]
By Lemmas \ref{lem:tilted-reference} and \ref{lem:tilted-extra},
\[
 \frac{e^{nK_B}}{n}\E_{\Gamma_n}[e^{-W(0)}V(0)]
 \leq C\int_0^\infty e^{-\lambda_\vartheta r}\frac{h_n(r)}n\,dr\longrightarrow0.
\]
Indeed the integrand tends to zero pointwise and is bounded by $C_\vartheta\exp(-[\lambda_\vartheta-(\vartheta^2/2-1)]r)$, integrable by \eqref{eq:tilt-gap}. Let $\Phi_Q(z)=\E_{\Pi_z}\exp(-S_\vartheta(\nu_2))$ and let $\widehat{\PP}_{n,0}$ denote the terminal tilt as above. As $S_\vartheta(\nu_2)=W+V$ under the colored law,
\[
 \Phi_Q(n)=e^{-nK_B}\widehat{\E}_{n,0}[e^{-V(0)}].
\]
By $V\geq0$ and Jensen's inequality,
\[
 K_B\leq-\frac{1}{n}\log \Phi_Q(n)\leq K_B+\frac{\widehat{\E}_{n,0}V(0)}n.
\]
Consequently
\begin{equation}\label{eq:nonp-limit}
 \lim_{n\to\infty}-\frac{1}{n}\log \Phi_Q(n)=K_B.
\end{equation}

We next verify the strict inequality $K_Q:=-\log \Phi_Q(1)>K_B$. Under $\Gamma_1$ select an initial $B$ particle by a measurable rule, possible by Lemma \ref{lem:color}. The reference reservoir of all other initial roots (including the source) has an almost surely finite maximal position on $[0,1]$ by Technical Lemma \ref{lem:reservoir}. For a sufficiently large deterministic $D$, the event that this maximum is at most $D$ has positive probability. Conditional on the initial state, the selected particle's drivers are independent of this other reservoir. With positive conditional probability the selected particle makes no reproduction proposal up to time one and ends in $J=(D+2R,D+5R/2)$. Thus the intersection of these events has positive probability. On it the selected $B$ particle is isolated in the full terminal population. By stationarity,
\[
 \PP_{\Gamma_1}(\exists v\in\nu_B(0)\cap J:n_0(v)=0)>0.
\]
Because $|J|<R$, at most one isolated particle lies in $J$. The expected number of $B$-to-$C$ births from isolated parents in $J$ during $(0,1]$ is, by compensation,
\[
 (1-b)\int_0^1\E_{\Gamma_1}\left[\sum_{v\in\nu_B(s)\cap J}\ind_{\{n_s(v)=0\}}\right]ds>0.
\]
Here $f(0)=1>b$; the integrand is bounded by one, and the pre-proposal convention gives the same time integral. With positive probability such a birth occurs, and its $C$ child persists to time one. Invariance implies $\PP_{\Gamma_1}(V(0)>0)>0$. Since $W(0)$ and $V(0)$ are finite almost surely,
\begin{equation}\label{eq:nonp-strict}
 \Phi_Q(1)=\E_{\Gamma_1}e^{-W(0)-V(0)}<\E_{\Gamma_1}e^{-W(0)}=e^{-K_B}.
\end{equation}
This proves the strict inequality.

If $\mathcal Q_1$ were an exponentially decorated Poisson process with exponent $\sqrt2$, then translation by $\log n/\sqrt2$ would multiply the center intensity by $n$. Poisson superposition would give $\mathcal Q_n\overset{d}=\sum_{j=1}^n\mathcal Q_1^{(j)}$ for independent copies, hence $\Phi_Q(n)=\Phi_Q(1)^n$. Equations \eqref{eq:nonp-limit} and \eqref{eq:nonp-strict} contradict this equality for all sufficiently large integers $n$. This proves the theorem, with the stronger statement that these integers all violate superposition.
\end{proof}

\begin{remark}[Scope of the exclusion]\label{rem:nonp-scope}
The conclusion concerns independent identically distributed decorations of a Poisson process with deterministic exponential center intensity. It is not a claim about all Cox processes, all infinitely divisible laws, or cluster representations with dependent decorations. The tail bounds of Theorem \ref{th:tails} also rule out any other positive exponential exponent in an ordinary decorated Poisson representation of this kind: if the centers have intensity $ce^{-\gamma x}dx$ and the nonempty decorations have finite maxima $D$, the void formula gives $\PP(W\leq x)=\exp(-(c/\gamma)e^{-\gamma x}\E e^{\gamma D})$. A nondegenerate finite maximum requires the coefficient to be strictly positive and finite, so the two-sided tail order forces $\gamma=\sqrt2$. The proof above does not show strict failure of the marginal superposition identity for every fixed pair of intensities.
\end{remark}

\subsection{Two further structural consequences}
The preceding theorem excludes ordinary decorated Poisson representations of the joint law and of any marked law projecting to the terminal population. For these laws one can also rule out superposition for every pair of positive intensities.

\begin{proposition}[Pairwise non-superposition of the joint and age-marked laws]\label{prop:marked-nonp}
Let $\mathcal A_z$ be the image of $\mathcal M_z$ under $(x,r,\xi)\mapsto(x,r)$. For every $z_1,z_2>0$, with independent summands in each convolution,
\[
 \Pi_{z_1}*\Pi_{z_2}\ne\Pi_{z_1+z_2},\qquad
 \law(\mathcal A_{z_1})*\law(\mathcal A_{z_2})\ne\law(\mathcal A_{z_1+z_2}).
\]
\end{proposition}
\begin{proof}
Put $h(x)=e^{\vartheta x}$ and $q(x)=1-e^{-h(x)}$. For the joint law, take $F(\mu_1,\mu_2)=e^{-S_\vartheta(\mu_1)-S_\vartheta(\mu_2)}$ and abbreviate $S=S_\vartheta(\mu_1)+S_\vartheta(\mu_2)$. Denote the drift operator by $\mathsf L$. The drift in It\^o's formula for this function is
\[
 \mathsf LF=e^{-S}\left[-d_\vartheta S+\tfrac12\vartheta^2\langle h^2,\mu_1+\mu_2\rangle
 -(1+\alpha)\langle q,\mu_1\rangle
 -\sum_{v\in\mu_2}f(n_\mu(v))q(X_v)\right].
\]
Its absolute value is bounded by $C e^{-S}(S+S^2)$, hence uniformly bounded. The Brownian quadratic variation rate and the absolute jump variation rate are bounded respectively by $C e^{-2S}S^2$ and $C e^{-S}S$. The reservoir and Technical Lemma \ref{lem:summation}, followed by these bounded estimates, justify It\^o's formula and taking expectations in stationarity without a first-moment assumption. In particular $\int\mathsf LF\,d\Pi_z=0$.

For independent stationary configurations $\boldsymbol\mu,\boldsymbol\nu$ of intensities $z_1,z_2$, compare the drift for their combined interacting dynamics with that for their separate dynamics, denoted by $\mathsf L_{\rm sep}$. For a terminal particle $v$ of $\boldsymbol\mu$, put $n_v=n_\mu(v)$ and $k_v=\nu_2([X_v-R,X_v+R])$, and define the symmetric notation for particles of $\boldsymbol\nu$. Then
\begin{align*}
 &(\mathsf L-\mathsf L_{\rm sep})F(\boldsymbol\mu+\boldsymbol\nu)\\
 &= F(\boldsymbol\mu+\boldsymbol\nu)\left[
 \sum_{v\in\mu_2}(f(n_v)-f(n_v+k_v))q(X_v)
 +\sum_{v\in\nu_2}(f(n_v)-f(n_v+k_v))q(X_v)\right].
\end{align*}
The expression is nonnegative. It is strictly positive with positive probability: the isolation argument in the proof of Theorem \ref{th:nonpoisson} applies to a selected terminal particle under any $\Pi_z$, and gives an interval $J$ of length less than $R$ containing an isolated terminal particle with positive probability. Under any $\Pi_{z'}$, at least $k_*$ distinct immigrant roots can lie in the same interval with positive probability. Indeed a selected persistent source particle can emit $k_*$ immigrants in $(0,1/2)$ and their independent persistent paths can all end in $J$ at time one, regardless of competition. Stationarity gives the assertion at the observation time. For independent systems both events thus occur simultaneously with positive probability, giving a term at least $(1-f(k_*))q(X_v)>0$ in brackets. Separate evolution is stationary, so the expectation of the combined drift is strictly positive. The combined law is not invariant, proving the joint assertion.

For the age-marked law, define $F_t(A)=\exp(-\int_{\{r\geq t\}}h(x)A(dx,dr))$. By the stationary window construction in Section \ref{sec:marked-limit},
\[
 \E F_t(\mathcal A_z)=\E_{\Pi_z}e^{-S^{\rm old}(t)},
\]
where $S^{\rm old}(t)$ is the weight of all terminal descendants of the terminal population present at time zero. Indeed, in a stationary window of length $L>t$, the weight of all descendants of the terminal population at time $L-t$ differs from the weight of the marked atoms with $r\geq t$ by at most the weight $U_L$ of descendants of the terminal population at the start of the window. By Lemma \ref{lem:family}, for every $\delta>0$,
\[
 \PP(U_L>\delta)\leq\E_{\Pi_z}[1\wedge (C\delta^{-1}e^{-\lambda_\vartheta L}S_\vartheta(\nu_2))]\longrightarrow0.
\]
The exponential test is bounded, so the two expectations have the same limit. The distribution of the first weight is independent of $L$ by stationarity; the marked weights increase to the full age-restricted weight in the compatible construction. Thus new immigrants affect competition but do not enter the weight directly. At time $u$ the drift of $e^{-S^{\rm old}(u)}$ is
\[
 G_u=e^{-S^{\rm old}(u)}\left[-d_\vartheta S^{\rm old}(u)
 +\tfrac12\vartheta^2\sum_{v\ {\rm old}}h(Y_v(u))^2
 -\sum_{v\ {\rm old}}f(n_u(v))q(Y_v(u))\right].
\]
Write $S_u=S^{\rm old}(u)$. As $q\leq h$ and $0\leq f\leq1$,
\[
 |G_u|\leq e^{-S_u}\big((|d_\vartheta|+1)S_u+\tfrac12\vartheta^2 S_u^2\big)\leq C_\vartheta.
\]
The Brownian quadratic variation rate and the absolute weighted jump variation rate for the exponential test are bounded respectively by $\vartheta^2 e^{-2S_u}S_u^2$ and $e^{-S_u}S_u$, also uniformly bounded. Technical Lemma \ref{lem:summation} and these estimates show that the martingale terms in It\^o's formula have zero expectation over bounded intervals. Consequently
\begin{equation*}
 \E F_t(\mathcal A_z)-\E F_0(\mathcal A_z)=\int_0^t\E G_u\,du.
\end{equation*}
We now justify the behavior of the drift at zero. Let $B(u)$ be the event that some two distinct terminal labels are at distance exactly $R$ at time $u$. For each pair in the countable reference reservoir, its difference after both labels are present spends zero Lebesgue time at $\pm R$ by Brownian occupation times. Taking a countable union gives $\int_0^1\ind_{B(u)}du=0$ almost surely. By stationarity and Tonelli, $\PP(B(0))=\int_0^1\PP(B(u))du=0$.

Work on this probability-one event and on the reservoir event $\mathcal R_1<\infty$, with no proposal at time zero. For each initial terminal label $w$, continuity of its path and the finite interaction radius imply that all possible neighbors for sufficiently small $u$ belong to a finite set of reference labels visiting a right half-line containing its neighborhood. Only finitely many of their activation or proposal times can occur in $[0,1]$. Thus no new such label is born for sufficiently small positive $u$. For each initially present candidate the strict distance margin at zero and continuity imply that its membership in the neighborhood of $w$ is constant for all sufficiently small positive $u$. In particular $n_u(w)\to n_0(w)$.

For a reference label $w$ with activation time $b_w\leq1$, put $r_w=\sup_{b_w\leq u\leq1}h(Y_w(u))$. We have $\sum_w r_w=\mathcal R_1<\infty$ and $\sum_w r_w^2\leq\mathcal R_1^2$. The terms in the three sums defining $G_u$ (set to zero before activation or for labels outside the old population) are bounded in absolute value by $r_w,r_w^2,r_w$, respectively. For an initially present terminal label each term converges to its time-zero value; for every other label the terms vanish for sufficiently small $u$, either because it is not of terminal type or because its activation time is positive. Dominated convergence for these countable sums gives $S_u\to S_\vartheta(\nu_2(0))$, convergence of the squared-weight sum and convergence of the competition sum. Consequently $G_u\to G(\nu_2(0))$ almost surely as $u\downarrow0$, where
\[
 G(\mu)=e^{-S_\vartheta(\mu)}\left[-d_\vartheta S_\vartheta(\mu)+\tfrac12\vartheta^2\langle h^2,\mu\rangle
 -\sum_{v\in\mu}f(n_\mu(v))q(X_v)\right].
\]
By the uniform bound on $G_u$, dominated convergence gives $\E G_u\to\E_{\Pi_z}G(\nu_2)$ as $u\downarrow0$. Taking the difference quotient of the integral identity, we obtain
\[
 \frac{\E F_t(\mathcal A_z)-\E F_0(\mathcal A_z)}{t}
 =\int_0^1\E G_{tr}\,dr
 \xrightarrow[t\downarrow0]{}\E_{\Pi_z}G(\nu_2).
\]
The last convergence is again dominated by $C_\vartheta$. This proves the asserted right derivative, without differentiating a discontinuous age restriction inside the expectation.
If the age-marked superposition identity held, its two sides would have equal expectations of $F_t$ for every $t$, and equal right derivatives at zero. For the independent superposition the same argument applies to the two independent reservoirs, with each neighbor count evaluated in its own system and with the sum of the two old weights in the exponential. The same deterministic bound on the drift holds with that total weight. The resulting right derivative is the separate drift in expectation for the function $e^{-S_\vartheta(\mu_2+\nu_2)}$ of old particles. It differs from $G(\mu_2+\nu_2)$ by exactly the same nonnegative competition correction displayed above, now with prefactor $e^{-S_\vartheta(\mu_2+\nu_2)}$. The isolation and immigrant events again give a strictly positive difference in expectation, contradicting equality of the derivatives. This proves the marked assertion.
\end{proof}

\begin{proposition}[Infinite local first moments]\label{prop:infinite-mean}
For each $z>0$ and each bounded interval $J$ of positive length, $\mathcal Q_z(J)<\infty$ almost surely but $\E\mathcal Q_z(J)=\infty$.
\end{proposition}
\begin{proof}
By \cite[Proposition 1.5, (1.24)]{CHL}, the source decoration $\mathcal D$ satisfies $\E\mathcal D([-v,0])\sim C_*e^{\sqrt2v}$ as $v\to\infty$, for some $C_*>0$. Tonelli gives
\[
 \E\langle e^{\sqrt2\,\cdot},\mathcal D\rangle
 =\sqrt2\int_0^\infty e^{-\sqrt2v}\E\mathcal D([-v,0])\,dv=\infty.
\]
The mean measure of the stationary source therefore gives infinite mass to every interval $I$ of positive length, by the Poisson formula:
\[
 \E_{\rho_z}\nu_1(I)=zc_*\int_I e^{-\sqrt2x}dx\,\E\langle e^{\sqrt2\,\cdot},\mathcal D\rangle=\infty.
\]
In a stationary evolution on $[0,1]$, count just the persistent immigrants born in $(0,1/2]$ whose positions at time one belong to $J$. Their mean is
\[
 \alpha\int_0^{1/2}\E\int p_{1-s}^{(-\sqrt2)}(y,J)\nu_1(s)(dy)\,ds=\infty,
\]
since the transition probability is uniformly positive for $s\in[0,1/2]$ and $y$ in any fixed compact interval of positive length, by the Gaussian density. These roots persist in the interacting terminal population, so the latter also has infinite mean count in $J$. Local finiteness follows from its finite exponential weight almost surely.
\end{proof}

\section{Discussion and open problems}
The main mechanism is the strictly positive reduction in the growth exponent of each terminal family, uniform over the surrounding population. At criticality this makes the immigration-age kernel integrable, restoring the logarithmic correction of the source. The stronger stationary identification uses a distinct mechanism: common immigrant trajectories guarantee a dense half-line in the moving frame, and the coupling drives the remaining discrepant labels into that half-line with positive probability. The discrepancy propagation estimate is not a uniform global contraction.

The proof is for fixed $\alpha,R>0$ and a fixed rate function. The centering and localization theorem uses only \eqref{eq:A}; the stationary identification additionally uses \eqref{eq:Bass}. The latter is a sufficient condition for the present coupling, not a necessary condition for convergence. In particular a positive limiting reproduction rate is allowed: its strict gap below one suffices in the dense region for exponents close to $\sqrt2$. We do not treat a general spatial interaction kernel or a time-dependent rate, and give no quantitative crossover when competition or its radius vanishes with time. The normalized stationary law is characterized dynamically, with stable convergence of the unmarked and immigration-marked processes. Theorem \ref{th:nonpoisson} excludes the classical independent decorated Poisson representation of the terminal marginal, not merely of the joint or marked laws. Its proof identifies the large-intensity logarithmic Laplace asymptotic with that of the constant-rate reference, strictly different from the exponent at unit intensity. This does not determine the full Laplace functional or settle whether the intrinsic maximum has a Gumbel law. Nor does it exclude all Cox or infinitely divisible representations. Natural further problems include the small-$\kappa$ crossover, the dependence of the invariant law on the interaction kernel, and a sharp equivalent for the right tail of its normalized maximum.

Theorem \ref{th:tails} identifies the exponential order of the intrinsic tail, and Proposition \ref{prop:single} identifies its finite-window analogue to first order in the source intensity. An open problem is whether $e^{\sqrt2 x}\PP(W>x)$ converges to a positive constant. A sufficient strengthening of the coupling would be
\[
\lim_{T\to\infty}\limsup_{\epsilon\downarrow0}\epsilon^{-1}
\PP_{\epsilon}(\Delta_0^{(2)}\cap(0,\infty)\ne\varnothing)=0,
\]
where the stationary system of source law $\rho_\epsilon$ is compared with one reset to the empty terminal population at $-T$, and the intersection notation refers to the positions of discrepant labels. The synchronization theorem establishes convergence for each fixed intensity but not this rare-event uniformity. Proposition \ref{prop:rareloc} does not control indirect interactions and therefore does not justify this exchange of limits. No exact equivalent for the interacting stationary tail is claimed.

\section*{Statements and Declarations}
\paragraph{Funding.} The author received no specific funding for this research.
\paragraph{Competing interests.} The author declares no financial or non-financial competing interests.
\paragraph{Author contributions.} The author initiated the study, directed the mathematical investigation, and reviewed successive versions of the manuscript. The use of artificial intelligence in the development and preparation of the manuscript is described below.
\paragraph{Data availability.} No datasets were generated or analysed during this theoretical study. The figures are schematic illustrations and do not represent empirical or simulated data.
\paragraph{Use of artificial intelligence.} During the preparation of this manuscript, the author used ChatGPT (OpenAI) to assist with drafting, copyediting, proofreading, and language refinement. The AI tool did not contribute to the scholarly reasoning or generate new intellectual content; all mathematical formulations, proofs, analytical results, and conclusions were independently developed, verified, and approved by the author, who takes full responsibility for the content of the article.


\begin{thebibliography}{99}
\bibitem{ABPmass} L. Addario-Berry, J. Berestycki and S. Penington, \emph{Branching Brownian motion with decay of mass and the nonlocal Fisher--KPP equation}, Comm. Pure Appl. Math. \textbf{72} (2019), 2487--2577. \href{https://doi.org/10.1002/cpa.21827}{doi:10.1002/cpa.21827}.
\bibitem{APmass} L. Addario-Berry and S. Penington, \emph{The front location in branching Brownian motion with decay of mass}, Ann. Probab. \textbf{45} (2017), 3752--3794. \href{https://doi.org/10.1214/16-AOP1148}{doi:10.1214/16-AOP1148}.
\bibitem{ABBS} E. A\"id\'ekon, J. Berestycki, E. Brunet and Z. Shi, \emph{Branching Brownian motion seen from its tip}, Probab. Theory Related Fields \textbf{157} (2013), 405--451. \href{https://doi.org/10.1007/s00440-012-0461-0}{doi:10.1007/s00440-012-0461-0}.
\bibitem{ABK} L.-P. Arguin, A. Bovier and N. Kistler, \emph{The extremal process of branching Brownian motion}, Probab. Theory Related Fields \textbf{157} (2013), 535--574. \href{https://doi.org/10.1007/s00440-012-0464-x}{doi:10.1007/s00440-012-0464-x}.
\bibitem{BGP} S. Baguley, A. G\"obel and M. Pappik, \emph{Uniqueness of locally stable Gibbs point processes via spatial birth-death dynamics}, Adv. Appl. Probab. \textbf{58} (2026), 526--561. \href{https://doi.org/10.1017/apr.2025.10030}{doi:10.1017/apr.2025.10030}.
\bibitem{Belloum} M. A. Belloum, \emph{The extremal process of a cascading family of branching Brownian motion}, preprint, 2022 (revised 2026), \href{https://arxiv.org/abs/2202.01584v3}{arXiv:2202.01584v3}.
\bibitem{BM} M. A. Belloum and B. Mallein, \emph{Anomalous spreading in reducible multitype branching Brownian motion}, Electron. J. Probab. \textbf{26} (2021), paper no. 61, 1--39. \href{https://doi.org/10.1214/21-EJP629}{doi:10.1214/21-EJP629}.
\bibitem{BDPKK} V. Bezborodov, L. Di Persio, D. Finkelshtein, Y. Kondratiev and O. Kutoviy, \emph{Fecundity regulation in a spatial birth-and-death process}, Stoch. Dyn. \textbf{21} (2021), 2050038. \href{https://doi.org/10.1142/S0219493720500380}{doi:10.1142/S0219493720500380}.
\bibitem{Biggins} J. D. Biggins, \emph{Spreading speeds in reducible multitype branching random walk}, Ann. Appl. Probab. \textbf{22} (2012), 1778--1821. \href{https://doi.org/10.1214/11-AAP813}{doi:10.1214/11-AAP813}.
\bibitem{BHmarked} A. Bovier and L. Hartung, \emph{Extended convergence of the extremal process of branching Brownian motion}, Ann. Appl. Probab. \textbf{27} (2017), 1756--1777. \href{https://doi.org/10.1214/16-AAP1244}{doi:10.1214/16-AAP1244}.
\bibitem{BHrep} A. Bovier and L. Hartung, \emph{Branching Brownian motion with self-repulsion}, Ann. Henri Poincar\'e \textbf{24} (2023), 931--956. \href{https://doi.org/10.1007/s00023-022-01223-8}{doi:10.1007/s00023-022-01223-8}.
\bibitem{Bramson} M. D. Bramson, \emph{Maximal displacement of branching Brownian motion}, Comm. Pure Appl. Math. \textbf{31} (1978), 531--581. \href{https://doi.org/10.1002/cpa.3160310502}{doi:10.1002/cpa.3160310502}.
\bibitem{CGS} X. Chen, C. Garban and A. Shekhar, \emph{The fixed points of branching Brownian motion}, Probab. Theory Related Fields \textbf{185} (2023), 839--884. \href{https://doi.org/10.1007/s00440-022-01183-4}{doi:10.1007/s00440-022-01183-4}.
\bibitem{CGS2} X. Chen, C. Garban and A. Shekhar, \emph{Domain of attraction of the fixed points of branching Brownian motion}, Ann. Appl. Probab. \textbf{34} (2024), 5351--5387. \href{https://doi.org/10.1214/24-AAP2093}{doi:10.1214/24-AAP2093}.
\bibitem{CCSZ} X. Chen, A. Chowdhury, A. Shekhar and S. Zhu, \emph{Locally finite fixed points of branching Brownian motion}, preprint, 2026, \href{https://arxiv.org/abs/2608.23202}{arXiv:2608.23202}.
\bibitem{CHL} A. Cortines, L. Hartung and O. Louidor, \emph{The structure of extreme level sets in branching Brownian motion}, Ann. Probab. \textbf{47} (2019), 2257--2302. \href{https://doi.org/10.1214/18-AOP1308}{doi:10.1214/18-AOP1308}.
\bibitem{GK} N. L. Garcia and T. G. Kurtz, \emph{Spatial birth and death processes as solutions of stochastic equations}, ALEA Lat. Am. J. Probab. Math. Stat. \textbf{1} (2006), 281--303. \href{https://alea.math.cnrs.fr/articles/v1/01-12.pdf}{Journal article}.
\bibitem{HLW} L. Hartung, O. Louidor and T. Wu, \emph{On the fluctuations of the extremal and cluster level sets of branching Brownian motion}, Probab. Theory Related Fields (2026), online first. \href{https://doi.org/10.1007/s00440-026-01477-x}{doi:10.1007/s00440-026-01477-x}.
\bibitem{Kabluchko} Z. Kabluchko, \emph{Persistence and equilibria of branching populations with exponential intensity}, J. Appl. Probab. \textbf{49} (2012), 226--244. \href{https://doi.org/10.1239/jap/1331216844}{doi:10.1239/jap/1331216844}.
\bibitem{LS} S. P. Lalley and T. Sellke, \emph{A conditional limit theorem for the frontier of a branching Brownian motion}, Ann. Probab. \textbf{15} (1987), 1052--1061. \href{https://doi.org/10.1214/aop/1176992080}{doi:10.1214/aop/1176992080}.
\bibitem{MRjump} H. Ma and Y.-X. Ren, \emph{Double jump in the maximum of two-type reducible branching Brownian motion}, Ann. Inst. Henri Poincar\'e Probab. Stat. \textbf{62} (2026), 1006--1038. \href{https://doi.org/10.1214/24-AIHP1545}{doi:10.1214/24-AIHP1545}.
\bibitem{MRintermediate} H. Ma and Y.-X. Ren, \emph{From 0 to 3: Intermediate phases between normal and anomalous spreading of two-type branching Brownian motion}, preprint, 2023 (revised 2024), \href{https://arxiv.org/abs/2312.13595}{arXiv:2312.13595}.
\bibitem{MaillardStable} P. Maillard, \emph{A note on stable point processes occurring in branching Brownian motion}, Electron. Commun. Probab. \textbf{18} (2013), paper no. 5, 1--9. \href{https://doi.org/10.1214/ECP.v18-2390}{doi:10.1214/ECP.v18-2390}.
\bibitem{MMconv} P. Maillard and B. Mallein, \emph{On the branching convolution equation $\mathcal E=\mathcal Z\circledast\mathcal E$}, Electron. Commun. Probab. \textbf{26} (2021), paper no. 59, 1--12. \href{https://doi.org/10.1214/21-ECP431}{doi:10.1214/21-ECP431}.
\bibitem{MaillardPain} P. Maillard and M. Pain, \emph{1-stable fluctuations in branching Brownian motion at critical temperature I: the derivative martingale}, Ann. Probab. \textbf{47} (2019), 2953--3002. \href{https://doi.org/10.1214/18-AOP1329}{doi:10.1214/18-AOP1329}.
\bibitem{MPcomp} P. Maillard and S. Penington, \emph{Branching random walk with non-local competition}, J. Lond. Math. Soc. \textbf{109} (2024), e12919. \href{https://doi.org/10.1112/jlms.12919}{doi:10.1112/jlms.12919}.
\bibitem{SZ} E. Subag and O. Zeitouni, \emph{Freezing and decorated Poisson point processes}, Comm. Math. Phys. \textbf{337} (2015), 55--92. \href{https://doi.org/10.1007/s00220-015-2303-2}{doi:10.1007/s00220-015-2303-2}.
\end{thebibliography}
\end{document}